%% file: main.tex
\pdfoutput=1
\documentclass[11pt]{amsart}
\input{preamble}

\title[Logarithmic growth of Bernoulli energy]{Logarithmic growth of Bernoulli energy for greedy sequences on the circle}
\author{K\"oksal Berkay Denkta\c{s}}
\address{Politecnico di Torino, Italy}
\urladdr{https://orcid.org/0009-0008-9261-1007}
\date{}

\begin{document}

\begin{abstract}
Starting with any finite list on the circle, add each new point at a
minimum of the potential generated by the previous points. For the
second Bernoulli kernel $B_2$, the energy grows at most logarithmically,
the potential stays bounded, and the arc count error is $O(\log n)$.
These conclusions hold for every choice among tied minima. The energy
and potential estimates answer the two questions of Brown and
Steinerberger for $B_2$, and the energy order is optimal. The proof
bounds how far the negative potential can fall below a chord after a
greedy insertion, then sums the contributions of dyadic scales. The energy
bound also holds for uniformly convex kernels with bounded endpoint slopes,
and for smoothly perturbed convex kernels with Fourier coefficients
comparable to $|k|^{-2}$.
\end{abstract}

\maketitle

\section{Introduction}

Let $\T=\mathbb R/\mathbb Z$ and write $\{t\}=t-\lfloor t\rfloor$.
For a continuous $1$-periodic kernel $f$, define the potential and energy of
$x_1,\dots,x_n\in\T$ by
\[
P_n^f(t)=\sum_{k=1}^n f(t-x_k),\qquad
E_n(f)=\sum_{k,\ell\le n}f(x_k-x_\ell)=\sum_{k\le n}P_n^f(x_k).
\]
From a prescribed list $x_1,\dots,x_m$, choose
$x_{n+1}\in\arg\min_{t\in\T}P_n^f(t)$ at each step $n\ge m$.
The list may be empty or contain repetitions, and any minimiser is admissible.
I call the result a \emph{greedy sequence for $f$ from $m$ points}. Every bound in this
article holds for every such sequence, whatever the initial list and whatever minimiser is
chosen at each step.

Brown and Steinerberger \cite[Open Problems~1 and 2]{BS} asked whether the
energy and the supremum norm of the potential grow at most logarithmically.
Their main example is the second Bernoulli kernel
\[
 B_2(t)=\{t\}^2-\{t\}+\tfrac16
       =\sum_{k\ne0}\frac{e^{2\pi ikt}}{2\pi^2k^2}.
\]
For this kernel write $P_n=P_n^{B_2}$ and $E_n=E_n(B_2)$.

\begin{theorem}[Bernoulli kernel]\label{thm:bernoulli}
Let $x_1,x_2,\dots$ be a greedy sequence for $B_2$ from $m$ points. Then for all $n\ge2$,
\begin{gather*}
E_n=O\bigl((m+1)^2\log n\bigr),\qquad
\|P_n\|_\infty\le 1+\frac m2,\\
\sup_I\,\bigl|\#\{k\le n:x_k\in I\}-n|I|\bigr|=O\bigl((m+1)\log n\bigr),
\end{gather*}
where $I$ runs over the arcs of $\T$, $|I|$ is the length of $I$, and the implied constants are
absolute.
\end{theorem}

The proof gives explicit constants. For $n\ge\max(m,2)$ and $J=\lceil\log_2 n\rceil$,
\begin{equation}\label{eq:mainB2}
E_n\le110J\Bigl(3+\frac{9m}8\Bigr)^2+4(2m+7)^2,
\end{equation}
and every half-open arc $I=(\alpha,\alpha+\ell]\bmod1$ with $0\le\ell<1$ satisfies
$\bigl|\#\{k\le n:x_k\in I\}-n\ell\bigr|\le (18+7m)J+4m+14$.
In this proof the factor $(m+1)^2$ comes from the initial points. Each of them can bend the
potential by a bounded amount, so it raises every increase between adjacent
secant slopes by a bounded amount, and the energy is quadratic in these increases.
A sharper argument in the supplement (see Section~\ref{sec:questions}) shows that the starting list
affects only the additive term.

The energy is the squared unnormalised periodic $L^2$ discrepancy.
In Fourier form it is the quadratic sum
\[
E_n=\sum_{j\ne0}\frac{\bigl|\sum_{k\le n}e^{2\pi ijx_k}\bigr|^2}{2\pi^2j^2}.
\]
Steinerberger \cite[\S20]{SteOpen} also singles out the energy and potential
questions for $B_2$. The same section asks about a weighted sum of absolute
Fourier coefficients, a different statistic.

The energy and arc count error have optimal order. Proinov's diaphony
lower bound gives $E_n\ge c\log n$ infinitely often for every sequence
\cite{Pro}. Kirk \cite[Theorem~5]{Kirk} gives a proof. Schmidt's lower
bound \cite{Sch} gives the analogous
statement for the supremum of the arc count error. Throughout,
$\log$ denotes the natural logarithm.

\begin{figure}[ht]
\centering
\input{fig_intro}
\caption{The potential $P_2$ is on the left, with dots marking the starting points
$\frac13$ and $\frac45$. The third point is placed at the minimum $\frac1{15}$.
The insertion changes the minimum at $\frac1{15}$ into a cusp at a local maximum of $P_3$,
shown on the right.}
\label{fig:intro}
\end{figure}
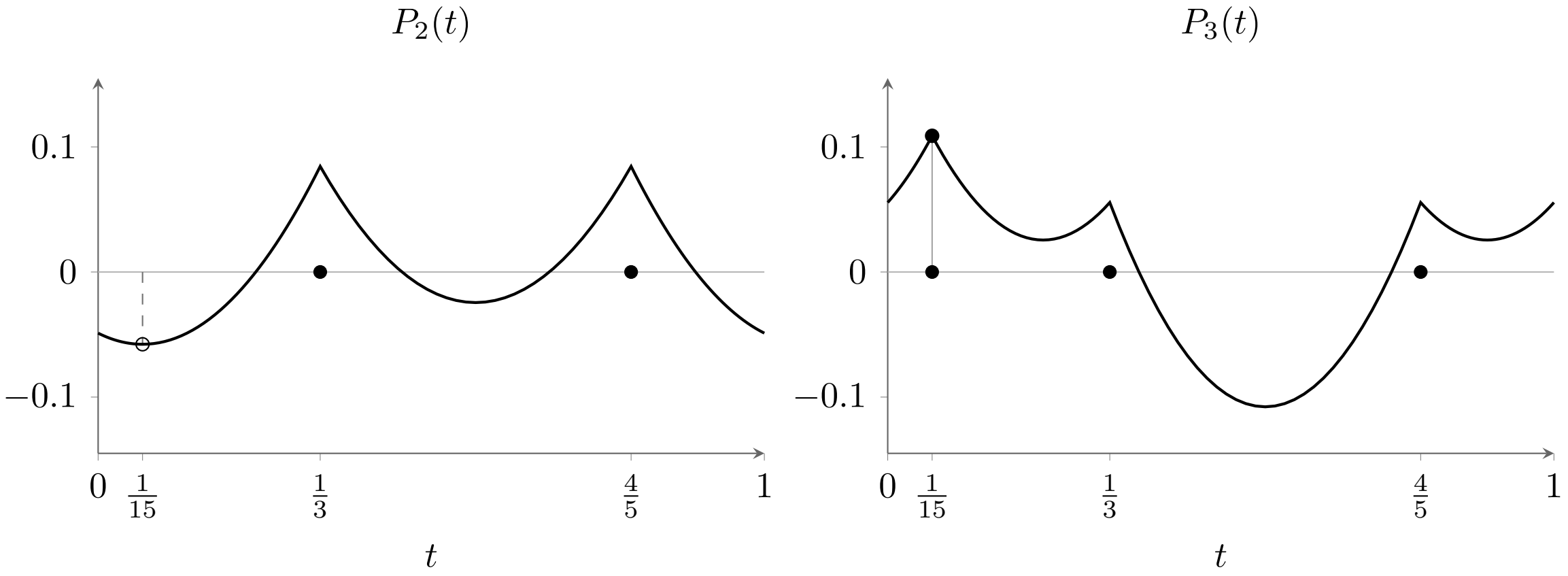

For a one-point start, Pausinger \cite[Theorem~2.1]{Pau} identified the
greedy sequences as specific permutations of the van der Corput sequence
with the same extreme discrepancy. For the smallest-minimiser rule
from zero, Kritzinger \cite[Theorem~4 and Remark~3]{Kri} obtained
the classical van der Corput order and recorded its logarithmic energy
bound. From arbitrary initial sets, Pausinger \cite[Theorem~2.6]{Pau}
obtained an $O(n^{2/3})$ bound for unnormalised extreme discrepancy.
Figure~\ref{fig:intro} shows the first greedy insertion from the two starting points
$\frac13$ and $\frac45$, the pair used by Brown and Steinerberger \cite[Figure~3]{BS}.

For the classical van der Corput sequence, the limit superior of
$E_n/\log_2 n$ is $1/18$, by the diaphony formula of Chaix and Faure
\cite[Theorems~4.2 and 4.13]{CF}. Whether $1/18$ bounds this limit superior
for every greedy sequence is open. Section~\ref{sec:questions} lists what the
supplement to this article proves about the constant.

\subsection{Extensions to other kernels}

The extensions need a kernel that is convex away from $0$ and whose two one-sided
slopes at $0$ are bounded; a corner at $0$ is allowed. Say that a $1$-periodic function $f$ is a
\emph{convex kernel with slopes at most $\sigma$} if $f$ is convex on $[0,1]$ and
\begin{equation}\label{eq:K}
f(w)\ge f(0)-\sigma w\quad\text{and}\quad f(1-w)\ge f(0)-\sigma w\qquad(0\le w\le1).
\end{equation}
Together with convexity these inequalities make $f$ continuous on $[0,1]$, so the potential
attains a minimum.
For $B_2$ one can take $\sigma=1$, and for minus the chordal distance $-|2\sin\pi x|$ one can take
$\sigma=2\pi$. The chord argument bounds the oscillation of every such greedy potential.
In particular, this bound gives the potential estimate in
Theorem~\ref{thm:bernoulli} with $\sigma=1$.

\begin{theorem}\label{thm:pot}
Let $f$ be a convex kernel with slopes at most $\sigma$, and let $x_1,x_2,\dots$ be a greedy sequence
for $f$ from $m$ points. Then for all $n\ge m$ and all $s,t\in\T$,
\[
P_n^f(t)-P_n^f(s)\le\sigma\Bigl(1+\frac m2\Bigr).
\]
If $f$ is continuous with $\int_0^1f=0$, then also $|P_n^f(t)|\le\sigma(1+\frac m2)$.
\end{theorem}

Say that $f$ is \emph{uniformly convex} with constant $c>0$ if
$f-\frac c2B_2$ is convex on $[0,1]$. For twice differentiable $f$ this
means $f''\ge c$ on $(0,1)$. The Bernoulli kernel has $c=2$.
Uniform convexity lets the chord estimate for $f$ control the
Bernoulli energy of the same points.

\begin{theorem}\label{thm:main}
Let $f$ be a continuous convex kernel with slopes at most $\sigma$, with $\int_0^1f=0$, and uniformly
convex with constant $c>0$. Then every greedy sequence for $f$ from $m$ points satisfies
$E_n(f)=O_{c,\sigma,m}(\log n)$ for $n\ge2$. An explicit bound is given at the end of
Section~\ref{sec:uc}.
\end{theorem}

In the discussion after \cite[Corollary~2]{BS}, Brown and Steinerberger
ask the energy question when the Fourier coefficients are comparable
to $|k|^{-2}$. The next theorem gives the logarithmic energy bound
when such a kernel is convex up to a smooth perturbation. The point is that
$f$ itself need not be convex.
Proposition~\ref{prop:lower-only} shows that the lower Fourier bound
alone allows polynomial energy growth.

\begin{theorem}\label{thm:nc}
Let $f(t)=\sum_{k\ge1}2c_k\cos(2\pi kt)$ with $a/k^2\le c_k\le b/k^2$ for some $a,b>0$, so that
$\widehat f(\pm k)=c_k$. Suppose that $f=F+p$, where $F$ is a convex kernel with slopes at most
$\sigma$ and $p$ is an even function with $\sum_{k\ge1}k^3|\widehat p(k)|<\infty$, for example a
trigonometric polynomial. Then every greedy sequence for $f$ from $m$ points satisfies
\[
E_n(f)\le A_0+A_1\log_2n\qquad\text{and}\qquad\|P_n^f\|_\infty\le\sqrt{f(0)\,(A_0+A_1\log_2n)}
\]
for $n\ge2$, where $A_0$ and $A_1$ depend only on $a,b,\sigma,m$ and $p$.
\end{theorem}

For example, $f=B_2+2\lambda\cos(2\pi x)$ with $\lambda\ge0$ has this form with $F=B_2$. For
$\lambda>1/(4\pi^2)$ it is not convex, since $f''=2-8\pi^2\lambda\cos(2\pi x)$ is negative near $0$.

Taking $p=0$ also covers minus the chordal distance. Its greedy sequences maximise sums
of Euclidean distances on the unit circle. Its curvature $2\pi^2\sin\pi x$ tends to zero
at the endpoints.
For a single starting point, the logarithmic energy bound already follows
from the chordal asymptotics of L\'opez-Garc\'ia and McCleary
\cite[Theorem~3.18]{LGM1}, also recorded in \cite[\S8.2]{BKMS}.
L\'opez-Garc\'ia and Mi\~na-D\'iaz \cite{LMD} give higher-order asymptotics
for greedy Riesz and logarithmic energies on the circle from one arbitrary
starting point. The next corollary allows an arbitrary initial list.

\begin{corollary}\label{cor:chordal}
Let $f(x)=\frac4\pi-|2\sin\pi x|$, the chordal kernel normalised to mean zero. Then
$f(x)=\sum_{k\ge1}\frac{8}{\pi(4k^2-1)}\cos(2\pi kx)$, and every greedy sequence for $f$ from
$m$ points satisfies $E_n(f)\le A_0+A_1\log_2n$ with $A_0,A_1$ depending only on $m$.
\end{corollary}

\begin{proof}
On $[0,1]$, $|2\sin\pi t|=2\sin\pi t$, whose integral is $4/\pi$.
The sine part of its complex Fourier integral vanishes by reflection about
$1/2$. For $k\ge1$ the product-to-sum identity gives
\[
\int_0^1\sin(\pi t)\cos(2\pi kt)\,dt
=\frac1\pi\left(\frac{1}{1+2k}+\frac{1}{1-2k}\right)
=-\frac{2}{\pi(4k^2-1)} .
\]
Thus $c_k=4/(\pi(4k^2-1))$, which lies between $1/(\pi k^2)$ and
$4/(3\pi k^2)$. The kernel is convex with slopes at most $2\pi$, so
Theorem~\ref{thm:nc} applies with $p=0$.
\end{proof}

\begin{proposition}\label{prop:lower-only}
For $1<s<2$ the kernel $f_s(t)=\sum_{k\ge1}k^{-s}\cos(2\pi kt)$ is continuous, even, has mean zero
and $\widehat f_s(k)=\frac12|k|^{-s}\ge\frac12|k|^{-2}$. Every list of $n\ge1$ points satisfies
$E_n(f_s)\ge2^{-s-1}n^{2-s}$.
\end{proposition}

On the circle, Brown and Steinerberger proved $W_2=O(n^{-1/2})$
\cite[Theorem~1]{BS} and showed that the logarithmic energy bound
would imply $W_2=O(\sqrt{\log n}/n)$
\cite[discussion after Corollary~2]{BS}. By Graham's formula
\cite[Remark~6]{Gra}, the empirical measure
$\mu_n=\frac1n\sum_{k\le n}\delta_{x_k}$ satisfies $W_2(\mu_n,dx)=\sqrt{E_n/2}/n$.
Theorem~\ref{thm:bernoulli} gives $O_m(\sqrt{\log n}/n)$ for $B_2$. The proof also bounds the Bernoulli
energy of sequences greedy for a uniformly convex kernel, giving the same rate with a constant
depending on $f$ and $m$.

\subsection{From the greedy step to the energy bound}
The chord estimate is written for $R=-P_n^f$, which has a maximum at
the greedy point. For $B_2$ I use $Q=R/2$, so that its right slope
$K=Q'_+$ jumps by one for each point. The change in $K$ over an arc
is the count error, and the energy is $E_n=2\int_0^1 K^2$
(Section~\ref{sec:Q}). A secant slope of $Q$ is an average of $K$ on
the corresponding interval. This is how the chord estimate enters a
bound on the squared norm of $K$.

\smallskip\noindent\emph{Step 1: control the gap below a chord.}
The greedy point maximises $Q$, so the old graph lies above the chord
at that point. The new summand is concave on either side of its kink
at the insertion. Splitting the chord there gives an inductive bound
on the gap (Theorem~\ref{thm:chord}). On a chord spanning a full turn
this bounds the oscillation of the potential. For two adjacent secants
of comparable lengths it bounds the increase from the left slope to
the right slope (Lemma~\ref{lem:B}).

\smallskip\noindent\emph{Step 2: count large downward slope changes.}
On a regular grid the adjacent slope changes sum to zero. Between large
drops the slopes must recover, and comparisons on grids of doubling mesh
bound the recovery across $M$ cells by a constant times $\log_2 M$ (Lemma~\ref{lem:chain}).
This gives an exponential bound on the number of large drops
(Lemma~\ref{lem:tail}) and a bound on the mean square of the changes
(Corollary~\ref{cor:l2}).

\smallskip\noindent\emph{Step 3: add the contributions of the grids.}
When a cell is halved, the increase in the squared norm of the cell
slopes is proportional to the square of the slope change at the midpoint.
Each dyadic level therefore costs a bounded amount. At the first mesh
of size at most $1/n$, a local point count (Lemma~\ref{lem:count})
bounds the error in replacing $K$ by its cell averages. There are
$\lceil\log_2 n\rceil$ levels, each costing a bounded amount, and this is where
$\log n$ comes from (Section~\ref{sec:main}).

\smallskip
Sections~\ref{sec:uc} and~\ref{sec:nc} extend the argument to other kernels.
The chord estimate is the circle version of an estimate for Kritzinger's
greedy $L^2$ sequence on the unit interval, see \cite{Den1,Den2}.

\section{The potential as a graph}\label{sec:Q}

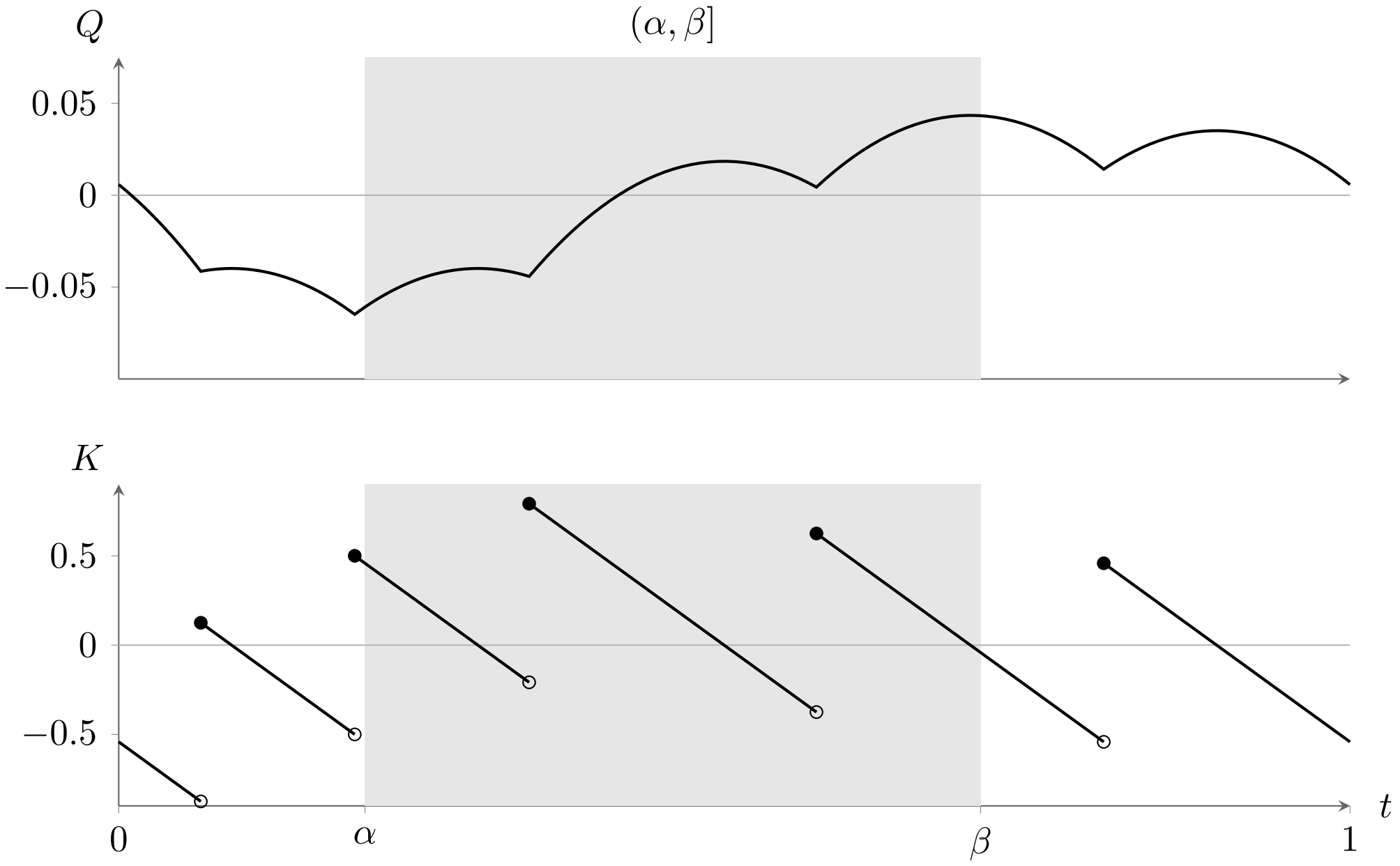
\begin{figure}[H]
\centering
\input{fig_QK}
\caption{The Bernoulli potential $Q=-\frac12P_n$ and its right slope $K$ for the first five
points from $\frac13,\frac45$. Filled dots give the values of $K$ at its jumps and open dots
give its left limits. The shaded arc contains two points and has length $1/2$, so
$K(\beta)-K(\alpha)=2-5/2$.}
\label{fig:QK}
\end{figure}

Fix points $x_1,\dots,x_n$ and set
\[
Q(t)=-\tfrac12P_n^{B_2}(t),\qquad
K(t)=Q'_+(t)=\sum_{k\le n}\Bigl(\tfrac12-\{t-x_k\}\Bigr).
\]
A term $-\tfrac12B_2(t-x_k)$ is a downward parabola in $\{t-x_k\}$. Its slope decreases from
$\frac12$ to $-\frac12$ around the circle and jumps back up by one at $x_k$. Thus $Q$ is
continuous and has curvature $-n$ between points, and $K$ jumps up by the multiplicity at
each point (Figure~\ref{fig:QK}).

The change in $K$ over an arc counts its points, as in Figure~\ref{fig:QK}.
For $0\le\ell<1$ and every $\alpha$,
\begin{equation}\label{eq:arc}
K(\alpha+\ell)-K(\alpha)=\#\{k:x_k\in(\alpha,\alpha+\ell]\bmod1\}-n\ell .
\end{equation}
Indeed, $\{\alpha+\ell-x_k\}-\{\alpha-x_k\}$ equals $\ell$, or $\ell-1$ exactly when $x_k$ lies in
the arc $(\alpha,\alpha+\ell]$ modulo $1$. The choice of right slope includes the right
endpoint and omits the left one.

The energy is twice the mean square of $K$.
\begin{equation}\label{eq:EK}
E_n=2\int_0^1K(t)^2\,dt .
\end{equation}
To verify \eqref{eq:EK}, expand $K^2$ into a sum over pairs. In the term for
$a,b$, translate $a$ to $0$ and put $r=\{b-a\}$. On $[0,1)$ the first
factor is $\frac12-t$ and the second is $\frac12-t+r-\mathbf 1_{[0,r)}(t)$.
Since the first factor has mean zero, the integral of the product is
\[
\int_0^1(\tfrac12-t)^2\,dt-\int_0^r(\tfrac12-t)\,dt
=\tfrac1{12}-\tfrac r2+\tfrac{r^2}2
=\tfrac12B_2(r)=\tfrac12B_2(a-b),
\]
since $B_2(r)=r^2-r+\frac16$ on $[0,1)$ and $B_2$ is even.
Summing proves the periodic $L^2$ discrepancy identity
\eqref{eq:EK}. In fact, by \eqref{eq:arc} the squared periodic discrepancy
is the average of $(K(\alpha+\ell)-K(\alpha))^2$ over $\alpha,\ell\in[0,1]$.
The average of the cross term vanishes since $K$ has mean zero, leaving
$2\int_0^1K^2$ (compare \cite[\S4.2]{Kri}).

The greedy rule chooses the next point at a maximum of $Q$. At a maximum the slope cannot jump up,
so the maximum is away from the old points.

\section{Greedy steps and chords}\label{sec:chord}

\subsection{The chord gap}
In this section $f$ is a convex kernel with slopes at most $\sigma$. Set $R=-P_n^f$, so
$R=2Q$ when $f=B_2$. I control $R$ by measuring the signed gap $\Gamma_R$ below its chords.

For a function $F$ and $a\le t\le b$ with $a<b$ let
\[
\Gamma_F(a,t,b)=\frac{(b-t)F(a)+(t-a)F(b)}{b-a}-F(t)
\]
be the amount by which $F(t)$ lies below the chord of $F$ over $[a,b]$. It is linear in $F$ and
$\le0$ for concave $F$. It splits at any intermediate $x$: for $a<t\le x<b$,
\begin{equation}\label{eq:split}
\Gamma_F(a,t,b)=\Gamma_F(a,t,x)+\frac{t-a}{x-a}\,\Gamma_F(a,x,b).
\end{equation}
On $[a,x]$ the two chord lines agree at $a$ and differ at $x$ by $\Gamma_F(a,x,b)$.
Their difference at $t$ is therefore $(t-a)/(x-a)$ times that gap. Reversing the interval
gives the formula for $x\le t<b$.

The greedy rule puts the next point $x$ at a maximum of $R$. Write
$R_{\rm new}=R+\kappa$, where $\kappa(t)=-f(t-x)$. Because $f$ is convex on $[0,1]$, the term $\kappa$ is concave on every arc
of length at most $1$ that does not contain $x$ in its interior. At $x$ itself, $\kappa$ has an
upward kink. Its value at $x$ is $-f(0)$, and \eqref{eq:K} bounds the values at $a$ and $b$ by
$-f(0)+\sigma(x-a)$ and $-f(0)+\sigma(b-x)$ respectively. The chord over $[a,b]$ takes at $x$
the value
\[
\frac{(b-x)\kappa(a)+(x-a)\kappa(b)}{b-a}\le-f(0)+2\sigma\,\frac{(x-a)(b-x)}{b-a},
\]
and $(x-a)(b-x)\le\frac14(b-a)^2$. Hence
\begin{equation}\label{eq:kink}
\Gamma_\kappa(a,x,b)\le2\sigma\,\frac{(x-a)(b-x)}{b-a}\le\frac\sigma2(b-a).
\end{equation}

\begin{theorem}[chord estimate]\label{thm:chord}
Let $x_1,\dots,x_n$ be obtained from an arbitrary list of $m$ points by greedy steps for $f$. Then
for all $a\le t\le b$ with $0<b-a\le1$,
\[
\Gamma_R(a,t,b)\le\frac{\sigma m}2(b-a)+2\sigma\sqrt{(t-a)(b-t)} .
\]
\end{theorem}

\begin{proof}
Write $\rho_0=\frac{\sigma m}2$. Each initial term contributes at most $\frac\sigma2(b-a)$
by \eqref{eq:kink} and the splitting formula at its kink. This gives the initial bound.

Now assume the estimate for $R$. If no lift of $x$ lies in $(a,b)$, the new term is concave
on $[a,b]$ and the gap can only decrease. Otherwise let $x$ be the lift in $(a,b)$.
Since $R(a)\le R(x)$ and $R(b)\le R(x)$, the old chord gap at $x$ is nonpositive.
Figure~\ref{fig:chord} shows the chords used in the split at $x$. By \eqref{eq:kink},
\[
\Gamma_{R_{\rm new}}(a,x,b)\le2\sigma\,\frac{(x-a)(b-x)}{b-a}.
\]
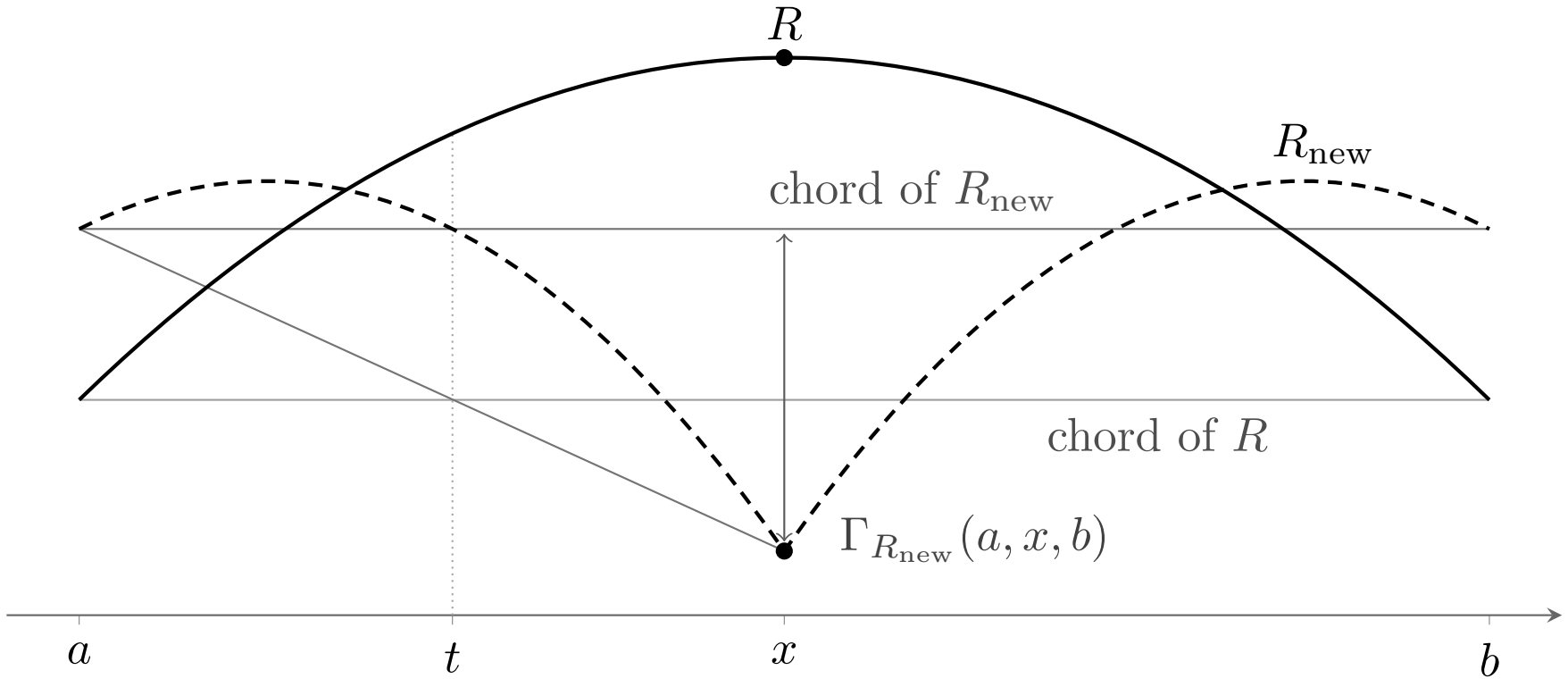
\begin{figure}[H]
\centering
\input{fig_chord}
\caption{The old graph $R$ lies above its chord at the greedy point $x$.
The arrow marks the gap below the full chord of $R_{\rm new}$. The thin diagonal is the
chord of $R_{\rm new}$ over $[a,x]$, used to estimate the gap at $t$.}
\label{fig:chord}
\end{figure}

Suppose $t\le x$. The case $t\ge x$ follows by reversing the interval. On $[a,x]$ the new term
is concave, so $\Gamma_{R_{\rm new}}(a,t,x)\le \rho_0(x-a)+2\sigma\sqrt{uv}$ by induction,
where $u=t-a$ and $v=x-t$. Put $w=b-x$, so that $u+v+w=b-a$. The splitting formula
\eqref{eq:split} passes the gap at $x$ to $t$ with weight $\frac u{u+v}$, and
$\frac u{u+v}\cdot2\sigma\frac{(u+v)w}{b-a}=2\sigma\frac{uw}{b-a}$. So
\[
\Gamma_{R_{\rm new}}(a,t,b)\le \rho_0(x-a)+2\sigma\sqrt{uv}+2\sigma\frac{uw}{b-a}
\le \rho_0(b-a)+2\sigma\Bigl(\sqrt{uv}+\frac{uw}{b-a}\Bigr).
\]
It remains to see that $\sqrt{uv}+\frac{uw}{b-a}\le\sqrt{u(v+w)}=\sqrt{(t-a)(b-t)}$. Put
$r=\sqrt{u(v+w)}$ and $s=\sqrt{uv}$, so $s\le r$ and $uw=r^2-s^2=(r-s)(r+s)$.
By the AM--GM inequality $r+s\le2r=2\sqrt{u(v+w)}\le u+v+w=b-a$. Hence
$\frac{uw}{b-a}\le r-s$, which is the claim.
\end{proof}

\begin{proof}[Proof of Theorem~\ref{thm:pot}]
I apply Theorem~\ref{thm:chord} with $a=s$, $b=s+1$ and the lift of $t$ in $[s,s+1)$.
By periodicity the chord is constant, so $\Gamma_R(s,t,s+1)=P_n^f(t)-P_n^f(s)$.
The bound follows from $\sqrt{(t-s)(s+1-t)}\le\frac12$. If $f$ has mean zero, then $P_n^f$ has
mean zero, so its absolute value is at most its oscillation.
\end{proof}

\begin{example}\label{ex:chordal}
For $f(x)=-|2\sin\pi x|$ the greedy rule maximises the sum of Euclidean distances
$\sum_k|z-z_k|$ from the points $z_k=e^{2\pi ix_k}$ on the unit circle, a problem studied in
\cite{LGM1,BKMS}. Theorem~\ref{thm:pot} says that, whatever the $m$ initial points, this sum varies
over the circle by at most $2\pi(1+\frac m2)$ for all $n\ge m$.
\end{example}

\subsection{Adjacent secant slopes}
For $a<t<b$ define the secant slope and the secant-slope increase by
\[
\Sl_F(a,b)=\frac{F(b)-F(a)}{b-a},\qquad
\Delta_F(a,t,b)=\Sl_F(t,b)-\Sl_F(a,t).
\]
For $F=Q$ I write $\Sl$ and $\Delta$. As the value at $t$ moves below the
full chord by $\Gamma_F(a,t,b)$, the left secant slope falls by
$\Gamma_F(a,t,b)/(t-a)$ and the right one rises by
$\Gamma_F(a,t,b)/(b-t)$. Their difference is therefore
\[
\Delta_F(a,t,b)=\left(\frac1{t-a}+\frac1{b-t}\right)\Gamma_F(a,t,b).
\]
For $B_2$, the chord estimate with $R=2Q$ bounds this difference when the
two intervals have comparable lengths.

\begin{lemma}\label{lem:B}
If $a<t<b$, $b-a\le1$ and the two arms are comparable, $\frac12\le\frac{t-a}{b-t}\le2$, then
\[
\Delta(a,t,b)\le \rho:=3+\frac{9m}8 .
\]
\end{lemma}

\begin{proof}
Put $u=t-a$ and $v=b-t$. For $B_2$ one can take $\sigma=1$, and $\Gamma_Q=\frac12\Gamma_R$, so
Theorem~\ref{thm:chord} gives $\Gamma_Q(a,t,b)\le\frac m4(u+v)+\sqrt{uv}$. Hence
\[
\Delta(a,t,b)=\frac{u+v}{uv}\,\Gamma_Q(a,t,b)\le\frac m4\cdot\frac{(u+v)^2}{uv}+\frac{u+v}{\sqrt{uv}} .
\]
For $\frac12\le u/v\le2$ we have $(u+v)^2\le\frac92uv$, so the right side is at most
$\frac98m+\frac3{\sqrt2}<3+\frac{9m}8$.
\end{proof}

\section{Large downward changes of cell slope}\label{sec:rare}

Lemma~\ref{lem:B} bounds the increase between adjacent cell slopes on any grid.
There is no corresponding pointwise lower bound. Periodicity forces the changes around
a grid to sum to zero, and I use this to bound their mean square. From here to the end of
Section~\ref{sec:main}, the greedy rule enters only through Lemma~\ref{lem:B} and, in
Lemma~\ref{lem:count}, through the chord estimate. Section~\ref{sec:uc} reuses the argument
for other kernels because of this.

\subsection{Climbing back is slow}
\begin{lemma}[chain]\label{lem:chain}
Let $s>0$, $\alpha\in\mathbb R$ and $M\ge1$ an integer with $Ms\le1$. Then
\[
\Sl\bigl(\alpha+(M-1)s,\ \alpha+Ms\bigr)-\Sl(\alpha,\ \alpha+s)\le3\rho\log_2M .
\]
\end{lemma}

Across $M$ cells there are $M-1$ moves. Applying Lemma~\ref{lem:B} at every move would
cost $(M-1)\rho$. Pairing the interior cells allows the comparison to proceed on the grid
of mesh $2s$.

\begin{proof}
I induct on $M$. For $M=1$ the two slopes coincide. For $M=2,3$, one or two applications of
Lemma~\ref{lem:B} with equal arms give the bound. Suppose first that $M=2M'+2\ge4$ is even.
Compare the first cell with the double cell $[\alpha+s,\alpha+3s]$. On the coarser grid
the induction hypothesis compares this double cell with
$[\alpha+(M-3)s,\alpha+(M-1)s]$. A final comparison takes the slope to the last fine cell
(Figure~\ref{fig:chain}). The first and last comparisons cost at most $\rho$ each, so the
total increase is at most $2\rho+3\rho\log_2 M'\le3\rho\log_2 M$.

\begin{figure}[H]
\centering
\input{fig_chain}
\caption{The chain lemma for $M=8$. The slanted arrows use the $1{:}2$ and $2{:}1$ cases of
Lemma~\ref{lem:B}. The horizontal arrows show the comparisons on the coarser grid.}
\label{fig:chain}
\end{figure}
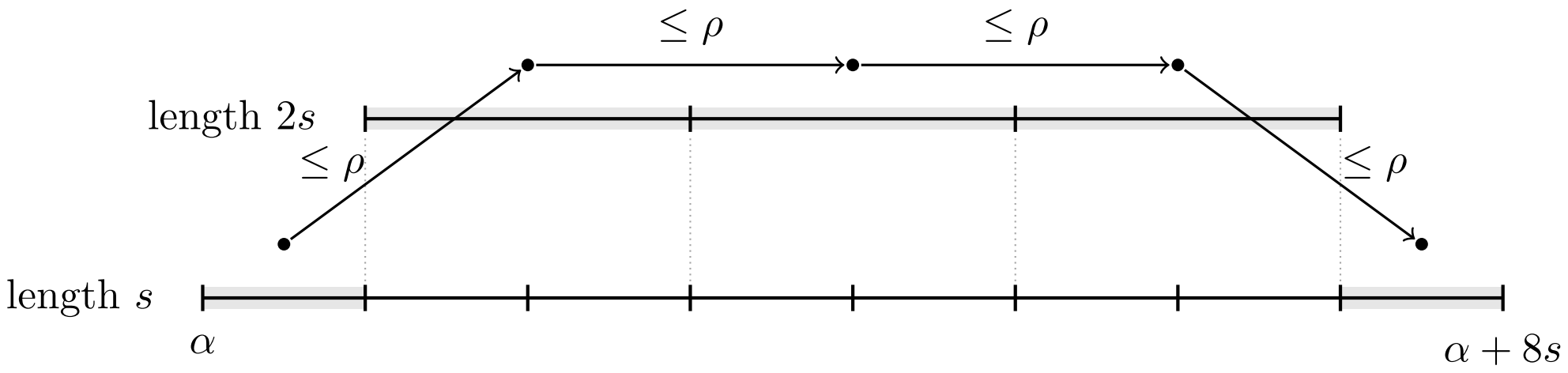

If $M=2M'+3\ge5$ is odd, the last double cell is
$[\alpha+(M-4)s,\alpha+(M-2)s]$. Two fine cells follow it, so one more comparison is needed.
The total cost is at most $3\rho+3\rho\log_2 M'\le3\rho\log_2 M$.
\end{proof}

\subsection{Counting large drops}
Fix $N\ge2$. For a grid index $x\in\mathbb Z$, the grid point is $x/N$ and the left and
right cell slopes are $\Sl^-_{N,x}$ and $\Sl^+_{N,x}$. Lemmas~\ref{lem:B} and~\ref{lem:chain}
hold at every position, so everything in this subsection holds equally for the shifted grid
$(x+\theta)/N$ with any origin $\theta$. Write
\[
d_{N,x}=\Sl^+_{N,x}-\Sl^-_{N,x}
\]
for their difference. By Lemma~\ref{lem:B}, $d_{N,x}\le \rho$. Periodicity gives
$d_{N,x+N}=d_{N,x}$ and $\sum_{x=0}^{N-1}d_{N,x}=0$.

So large drops at some grid points must be balanced by increases across the stretches
between them. Since the slope rises only logarithmically across a stretch
(Lemma~\ref{lem:chain}), there cannot be many large drops.

\begin{lemma}[tail]\label{lem:tail}
For every $\lambda\ge0$, at most $N\,2^{-\lambda/(3\rho)}$ of the $d_{N,x}$, $0\le x<N$, are smaller than
$-\lambda$.
\end{lemma}

\begin{proof}
Let $q_1<q_2<\dots<q_k$ be the grid indices in $[0,N)$ with $d_{N,x}<-\lambda$, assume $k\ge1$, and put
$q_{k+1}=q_1+N$. The gaps $M_i=q_{i+1}-q_i$ add up to $N$. In the sum of the drops, the left
slope at $q_{i+1}/N$ is paired with the right slope at $q_i/N$,
\[
\lambda k<\sum_{i=1}^k(-d_{N,q_i})=\sum_{i=1}^k\bigl(\Sl^-_{N,q_{i+1}}-\Sl^+_{N,q_i}\bigr).
\]
(This uses $\Sl^-_{N,q_{k+1}}=\Sl^-_{N,q_1}$.) The $i$-th term compares the first and last of $M_i$ cells, from the cell just right of
$q_i/N$ to the cell just left of $q_{i+1}/N$. Lemma~\ref{lem:chain} bounds it by
$3\rho\log_2M_i$. By concavity of the logarithm (Jensen's inequality with $\sum_iM_i=N$),
$\sum_i\log_2M_i\le k\log_2(N/k)$. Hence $\lambda<3\rho\log_2(N/k)$, that is,
$k<N2^{-\lambda/(3\rho)}$.
\end{proof}

\begin{corollary}\label{cor:l2}
$\sum_{x=0}^{N-1}d_{N,x}^2\le55\,N\rho^2$.
\end{corollary}

\begin{proof}
The positive parts contribute at most $N\rho^2$. For the negative parts put $\delta=3\rho$ and use
$y^2\le\sum_{i\ge0}(2i+1)\delta^2\,\mathbf 1[y>i\delta]$ for $y\ge0$. Indeed, rounding $y$
up to $r\delta$ gives the sum of the first $r$ odd integers times $\delta^2$.
By Lemma~\ref{lem:tail} the negative parts contribute at most
$N\delta^2\sum_{i\ge0}(2i+1)2^{-i}=6N\delta^2=54N\rho^2$, since
$\sum_{i\ge0}2^{-i}=\sum_{i\ge0}i2^{-i}=2$ gives $\sum_{i\ge0}(2i+1)2^{-i}=4+2$.
\end{proof}

\section{Bernoulli energy}\label{sec:main}

I stop refining the grid at the first mesh of size at most $1/n$. At that scale a cell contains
only a bounded number of points, so replacing $K$ by its cell average costs a bounded amount
in energy.

\subsection{Summing over dyadic grids}
Let $Q_j$ be the piecewise-linear interpolant of $Q$ on the grid $2^{-j}\mathbb Z$, and let
$F_j$ be the squared $L^2$ norm of its cell slopes.
\[
F_j=\int_0^1Q_j'(t)^2\,dt=2^j\sum_{i=0}^{2^j-1}\Bigl(Q\bigl(\tfrac{i+1}{2^j}\bigr)-Q\bigl(\tfrac i{2^j}\bigr)\Bigr)^2 .
\]
Halve every cell of the grid of mesh $2^{-j}$. If $a$ and $b$ are the slopes of $Q$ on the two
halves of a cell, then the slope on the whole cell is $\frac{a+b}2$, and
\[
\frac{a^2+b^2}2=\Bigl(\frac{a+b}2\Bigr)^2+\frac14(b-a)^2 .
\]
Here $b-a=d_{N,x}$ is the secant-slope increase at the midpoint $x/N$ of the cell, computed on the grid of
$N=2^{j+1}$ points. The midpoints are indexed by odd $x$ with $0\le x<N$. Integrating over
each cell and summing gives $F_{j+1}=F_j+\frac1{2N}\sum_{x\text{ odd}}d_{N,x}^2$. Since $Q$ is periodic,
$F_0=(Q(1)-Q(0))^2=0$. Corollary~\ref{cor:l2} gives, for every $J$,
\begin{equation}\label{eq:FJ}
F_J=\sum_{j<J}\frac1{2^{j+2}}\sum_{\substack{0\le x<2^{j+1}\\ x\text{ odd}}}d_{2^{j+1},x}^2\le\frac{55}2\,J\,\rho^2 .
\end{equation}
This is the Haar expansion of $Q'$ through level $J$, with a bounded contribution
at each level.

\subsection{Below the scale \texorpdfstring{$1/n$}{1/n}}
Take $J\ge1$ with $n\le2^J$, for instance $J=\lceil\log_2n\rceil$ when $n\ge2$.
It remains to
compare $K$ with the step function $Q_J'$, which on each cell of length $2^{-J}$ is the average of
$K$ over that cell.

\begin{lemma}\label{lem:count}
Let $0<w\le\frac12$ and $nw\le1$. Then every half-open arc of length $w$ contains at most $2m+6$ of
the points $x_1,\dots,x_n$.
\end{lemma}

\begin{proof}
Let $y$ be the midpoint of the arc and consider the second difference $Q(y+w)+Q(y-w)-2Q(y)$. It
equals $\Gamma_R(y-w,y,y+w)$, so by Theorem~\ref{thm:chord} it is at most $(m+2)w$.
The second difference integrates the second derivative against the tent $(w-|s-y|)_+$, which has
height $w$ and integral $w^2$. A single summand has curvature $-1$ and a unit slope jump at each
lift of $x_k$. The curvature contributes $-w^2$ and the jump contributes the height of the tent at
$x_k$, so the summand contributes $-w^2+(w-\delta_k)_+$, where $\delta_k$ is the circular distance from $y$
to $x_k$. Every point of the arc is within $w/2$ of $y$ and so
contributes at least $w/2-w^2$, and every other point at least $-w^2$. So
$\frac w2\cdot\#\{\text{points in the arc}\}\le(m+2)w+nw^2$, and the claim follows from $nw\le1$.
\end{proof}

Let $u<v$ lie in the same closed cell of length $w=2^{-J}$. Applying \eqref{eq:arc} to the arc
$(u,v]$, Lemma~\ref{lem:count} gives $-1\le-nw\le K(v)-K(u)\le2m+6$. So $K$ varies by at most
$2m+7$ on each closed cell, and it differs from its average there by at most $2m+7$. Thus
$|K-Q_J'|\le2m+7$, and with $K^2\le2Q_J'^2+2(K-Q_J')^2$,
\[
\int_0^1K^2\le2F_J+2(2m+7)^2 .
\]
Combining this with \eqref{eq:EK} and \eqref{eq:FJ},
\[
E_n\le4F_J+4(2m+7)^2\le110\,J\Bigl(3+\frac{9m}8\Bigr)^2+4(2m+7)^2 .
\]
This proves \eqref{eq:mainB2}.\qed

\section{Discrepancy}\label{sec:disc}

Energy uses the mean square of $K$. Arc discrepancy uses the difference of its values at two
endpoints, so I now bound $K$ pointwise for points chosen greedily for $B_2$.
Take the grid of $N=2^J\ge n$ cells with $J=\lceil\log_2n\rceil\ge1$, and write $\Sl_i$ for the slope of $Q$ on the $i$-th cell. Lemma~\ref{lem:chain}, applied once from
cell $i$ to cell $j$ and once from cell $j$ around the circle back to cell $i$, gives
$|\Sl_i-\Sl_j|\le3\rho J$ for all $i,j$. The slopes average to zero because $Q$ is periodic, so every
$|\Sl_i|\le3\rho J$. As in Section~\ref{sec:main}, $K$ differs from the slope of its cell by at most
$2m+7$. Hence $|K|\le3\rho J+2m+7$ everywhere, and by \eqref{eq:arc} every arc has count error at most
$2(3\rho J+2m+7)\le(18+7m)J+4m+14$.

By Schmidt's theorem \cite{Sch}, the order $\log n$ is optimal along
infinitely many prefix lengths.

\begin{proof}[Proof of Theorem~\ref{thm:bernoulli}]
The energy bound \eqref{eq:mainB2} was proved in Section~\ref{sec:main}, and the arc bound
above. The potential bound for $n\ge m$ is Theorem~\ref{thm:pot} with $\sigma=1$. For the
orders of growth, note that $J\le2\log_2n$ for $n\ge2$, $3+\frac{9m}8\le3(m+1)$ and
$2m+7\le7(m+1)$. If $n<m$, the $n$ points belong to the initial list, so $E_n\le n^2/6<m^2/6$,
$\|P_n\|_\infty\le n/6<1+\frac m2$, and every count error is at most $n<m$. Since $\log n\ge\log2$,
these are within the stated orders.
\end{proof}

\section{Uniformly convex kernels}\label{sec:uc}

Let $x_1,\dots,x_n$ be chosen greedily for a uniformly convex kernel $f$ as in
Theorem~\ref{thm:main}. I use the Bernoulli potential $Q=-P_n^{B_2}/2$
of these same points to measure discrepancy. The chord estimate applies
to $-P_n^f$, so the first task is to transfer its bound to the
adjacent-secant increases of $Q$.

The plan has three parts. First, the argument of Sections~\ref{sec:rare}
and~\ref{sec:main} needs only a bound on the secant-slope increases of $Q$
(Proposition~\ref{prop:HT}). Second, write $f=\frac c2B_2+g$ with $g$ convex. Then
$-P_n^f=cQ-P_n^g$, so the chord estimate for $f$ bounds $c$ times a secant increase of $Q$
plus the same secant increase of $-P_n^g$. The second term has no sign in general.

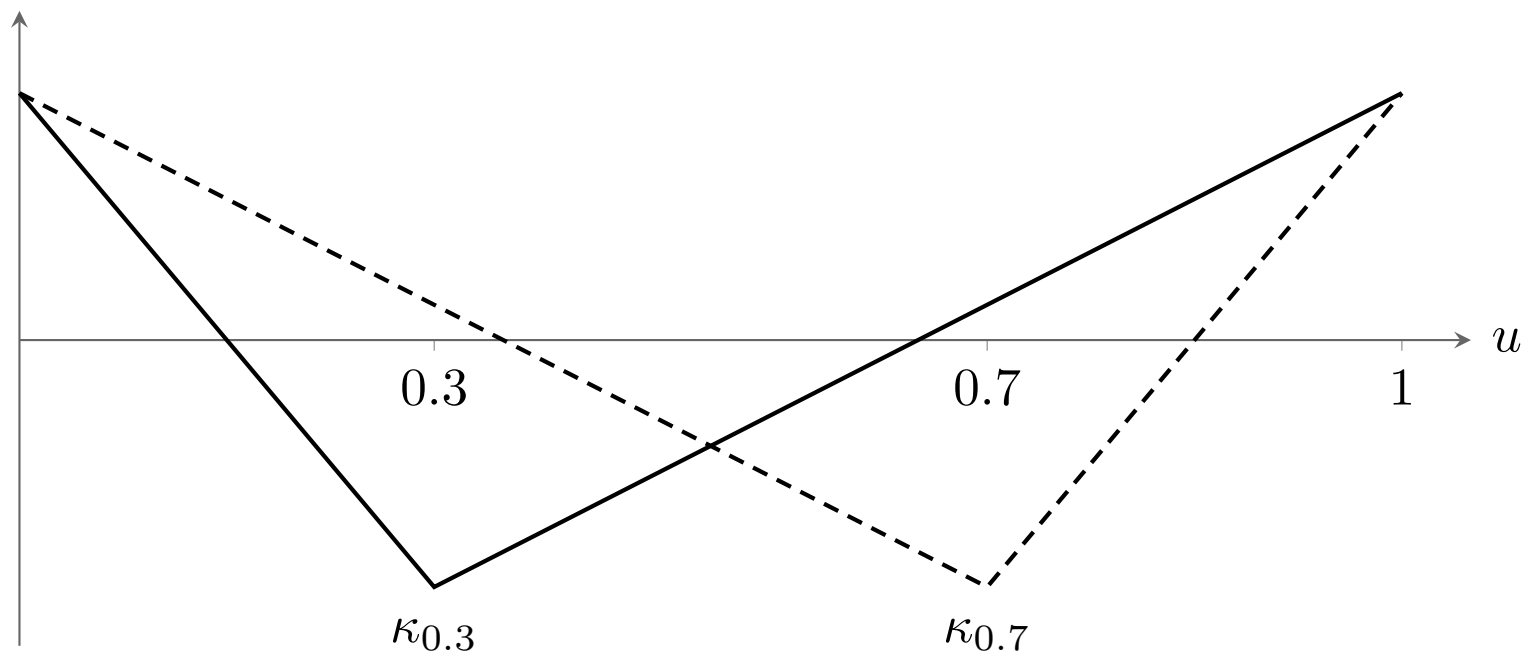
\begin{figure}[ht]
\centering
\input{fig_corner}
\caption{Corner kernels on one period: $\kappa_{0.3}$ (solid) and $\kappa_{0.7}$ (dashed).
Each is affine except for a slope increase of one at $s$, and takes equal values at $0$ and $1$.
A periodic convex kernel whose slope increases by $a_j$ at $s_j$ is, up to a constant,
$\sum_ja_j\kappa_{s_j}$.}
\label{fig:corner}
\end{figure}

The key observation is that a convex kernel $g$ is, up to a constant, a nonnegative mixture
of corner kernels $\kappa_s$ (Figure~\ref{fig:corner}), and each corner kernel is half the
difference of two translates of $B_2$. So $-P_n^g$ is a nonnegative combination of the
differences $Q-Q(\cdot-s)$ between $Q$ and its own translates. Keep the two arm lengths of a
secant fixed and slide the secant around the circle. At the position where the secant
increase of $Q$ is largest, it is at least the secant increase of every translate of $Q$, so
the secant increase of $-P_n^g$ is nonnegative there. At that position the chord estimate
for $f$ bounds $c$ times the secant increase of $Q$. Since the position is the worst one, the
bound holds everywhere (Lemma~\ref{lem:ucHT}). Third, the energy of $f$ is at most a constant
times the Bernoulli energy of the same points (Lemma~\ref{lem:Ecomp}).

\subsection{Energy from secant increases}
\begin{proposition}\label{prop:HT}
Let $x_1,\dots,x_n$ be any points, and suppose that $\Delta(a,t,b)\le \rho'$ for all $a<t<b$ with
$b-a\le1$ and $\frac12\le\frac{t-a}{b-t}\le2$, where $\rho'>0$. If $J\ge1$ and $n\le2^J$, then
\[
E_n\le110\,J\,\rho'^2+4(2\rho'+3)^2 .
\]
\end{proposition}

\begin{proof}
Sections~\ref{sec:rare} and~\ref{sec:main} use the greedy rule only through Lemma~\ref{lem:B}, and
through the chord estimate in Lemma~\ref{lem:count}. In the latter, the second difference
$Q(y+w)+Q(y-w)-2Q(y)=w\,\Delta(y-w,y,y+w)$ is now at most $\rho'w$, so the same argument bounds the
number of points in an arc of length $w$ by $2\rho'+2$, and $K$ varies by at most $2\rho'+3$ on each
cell. The rest of the proof is unchanged.
\end{proof}

\subsection{Secant increases of the Bernoulli potential}
Write $f=\frac c2B_2+g$. Then $g$ is convex on $[0,1]$ and satisfies \eqref{eq:K}
with the same $\sigma$, since $B_2(w)\le B_2(0)$ on $[0,1]$. A periodic convex kernel
with bounded endpoint slopes is a uniform limit, up to additive constants, of nonnegative
combinations of the corner kernels below. Each corner kernel is a difference of two
translates of $B_2$, so the potentials for these combinations can be expressed using $Q$.

\begin{lemma}[corner kernels]\label{lem:pq}
For $0\le s\le1$ put $\kappa_s(u)=\frac12(B_2(u)-B_2(u-s))$. On $[0,1]$
it is piecewise affine with a slope increase of one at $s$ when $0<s<1$.
For a finite sum $g=\sum_j a_j\kappa_{s_j}$ with $a_j\ge0$, set
$A=\sum_j a_j$. Then
\[
-P_n^g(t)=A Q(t)-\sum_j a_jQ(t-s_j).
\]
Let $\mathcal S$ be a linear operation on functions that commutes with translations, such as
$D_hF(t)=(F(t+h)-F(t))/h$ for fixed $h>0$, or the secant increase with fixed arms,
$\mathcal SF(\tau)=\Delta_F(a+\tau,t+\tau,b+\tau)$ for fixed $a<t<b$. If
$\mu_-\le\mathcal SQ\le\mu_+$ everywhere, then
\[
 A\bigl(\mathcal SQ-\mu_+\bigr)\le \mathcal S(-P_n^g)\le A\bigl(\mathcal SQ-\mu_-\bigr).
\]
\end{lemma}

\begin{proof}
Expanding the two Bernoulli polynomials on either side of $s$ gives
\[
\kappa_s(u)=\frac{s-s^2}{2}+(s-1)u+(u-s)_+ \qquad(0\le u\le1),
\]
where $v_+=\max(v,0)$. Summing the defining difference of translates over
the list gives the identity. Applying $\mathcal S$, each shifted copy $\mathcal SQ(\cdot-s_j)$ lies
between $\mu_-$ and $\mu_+$, and the weights $a_j$ are nonnegative, which gives both bounds.
\end{proof}

\begin{lemma}[approximation]\label{lem:approx}
Let $g$ be a convex kernel with slopes at most $\sigma$.
It is $\sigma$-Lipschitz on $[0,1]$. For an integer $N\ge1$ let
$d_j=N(g(j/N)-g((j-1)/N))$ for $1\le j\le N$, and
$a_j=d_{j+1}-d_j$ for $1\le j<N$. Then $a_j\ge0$, $\sum_j a_j\le2\sigma$,
and $g_N=\sum_{j=1}^{N-1}a_j\kappa_{j/N}$ satisfies
\[
|g(u)-g_N(u)-C_N|\le 3\sigma/N
\]
for all $u\in\mathbb R$ and some constant $C_N$. If $g$ has mean zero, then
$|C_N|\le3\sigma/N$ and $g_N\to g$ uniformly.
\end{lemma}

\begin{proof}
Convexity puts the slope of a secant between the slopes of the secants
extending it to the left and right endpoints. Those bounds give $-\sigma$
and $\sigma$ by \eqref{eq:K} and $g(0)=g(1)$. In particular,
$|d_j|\le\sigma$, and the $d_j$ are nondecreasing, so
$\sum_j a_j=d_N-d_1\le2\sigma$. The linear interpolant of $g$ on this grid
has the same slope jumps as $g_N$. Their difference is affine on $[0,1]$
and has equal endpoint values, so it is a constant $C_N$. Thus
$g=g_N+C_N$ at the grid points. Each corner kernel is $1$-Lipschitz on
$[0,1]$, so between grid points the error is at most
$(\sigma+2\sigma)/N$. Periodicity extends the bound from $[0,1]$ to all of $\mathbb R$.
If $g$ has mean zero, integrating the approximation gives $|C_N|\le3\sigma/N$ because
each corner kernel has mean zero. Thus $g_N\to g$ uniformly in this case.
\end{proof}

\begin{lemma}\label{lem:ucHT}
The Bernoulli secant increases $\Delta_Q$ satisfy the hypothesis of
Proposition~\ref{prop:HT} with $\rho'=\frac{2\sigma \rho}c>0$, where $\rho=3+\frac{9m}8$.
\end{lemma}

\begin{proof}
Convexity and periodicity of $g=f-\frac c2 B_2$ give $g(w)\le g(0)$ on $[0,1]$.
Thus $f(0)-\sigma w\le f(w)\le f(0)-\frac c2w(1-w)$, so $\sigma\ge c/2$ by taking
$w\downarrow0$. In particular $\rho'>0$.

Fix $a<t<b$ with $b-a\le1$ and comparable arms, and write
$\mathcal SF(\tau)=\Delta_F(a+\tau,t+\tau,b+\tau)$ for the secant increase with these arms.
The computation in the proof of Lemma~\ref{lem:B}, with $\sigma$ in place of $1$, turns the
chord estimate for $f$ into $\mathcal S(-P_n^f)\le\frac94\sigma m+\frac{6\sigma}{\sqrt2}\le2\sigma\rho$.
Since $-P_n^f=cQ-P_n^g$,
\[
c\,\mathcal SQ+\mathcal S(-P_n^g)=\mathcal S(-P_n^f)\le2\sigma \rho .
\]
The continuous periodic function $\mathcal SQ$ attains its maximum $\mu_+$ at some $\tau_0$.
Lemma~\ref{lem:pq}, applied to the approximations $g_N$ of Lemma~\ref{lem:approx}, gives
\[
\mathcal S(-P_n^{g_N})(\tau_0)\ge A\bigl(\mathcal SQ(\tau_0)-\mu_+\bigr)=0 .
\]
As $N\to\infty$, $g_N+C_N\to g$ uniformly, and $\mathcal S$ ignores additive constants and has fixed
arms, so $\mathcal S(-P_n^g)(\tau_0)\ge0$. Hence $c\,\mu_+\le2\sigma\rho$, and in particular
$\Delta_Q(a,t,b)=\mathcal SQ(0)\le\mu_+\le2\sigma\rho/c$.
\end{proof}

\subsection{Comparing energies}
\begin{lemma}\label{lem:Ecomp}
Under the kernel hypotheses of Theorem~\ref{thm:main}, including $\int_0^1 f=0$,
every list of points satisfies $E_n(f)\le(\frac c2+2\sigma)E_n$.
\end{lemma}

\begin{proof}
The energy is linear in the kernel, so $E_n(f)=\frac c2E_n+E_n(g)$. For a corner kernel
$\kappa_s=\frac12(B_2-B_2(\cdot-s))$,
\[
E_n(\kappa_s)=\frac12\Bigl(E_n-\sum_{k,\ell}B_2(x_k-x_\ell-s)\Bigr),\qquad
\sum_{k,\ell}B_2(x_k-x_\ell-s)=2\int_0^1K(t)K(t-s)\,dt ,
\]
the second identity by expanding the product into pairs, exactly as in the proof of
\eqref{eq:EK}. By the Cauchy--Schwarz inequality
and periodicity, the integral is at least $-\int_0^1K^2=-\frac12E_n$, so $E_n(\kappa_s)\le E_n$.
Hence $E_n(g_N)\le(\sum_ja_j)E_n\le2\sigma E_n$. Since $g$ has mean zero,
Lemma~\ref{lem:approx} gives uniform convergence, so $E_n(g)\le2\sigma E_n$.
\end{proof}

\begin{proof}[Proof of Theorem~\ref{thm:main}]
Let $n\ge\max(m,2)$ and $J=\lceil\log_2n\rceil$. By Lemma~\ref{lem:ucHT} and
Proposition~\ref{prop:HT}, $E_n\le110J(2\sigma \rho/c)^2+4(4\sigma \rho/c+3)^2$, and
Lemma~\ref{lem:Ecomp} gives the explicit bound
\[
E_n(f)\le\Bigl(\frac c2+2\sigma\Bigr)\Bigl(110\,J\Bigl(\frac{2\sigma \rho}c\Bigr)^2
+4\Bigl(\frac{4\sigma \rho}c+3\Bigr)^2\Bigr),\qquad \rho=3+\frac{9m}8 .
\]
For $2\le n<m$ note that $f$ takes values in $[f(0)-\frac\sigma2,f(0)]$ and has mean zero, so
$|f|\le\frac\sigma2$ and $E_n(f)\le\frac{\sigma m^2}2$.
\end{proof}

\section{Kernels that are convex up to a smooth perturbation}\label{sec:nc}

Throughout this section $f=F+p$ is as in Theorem~\ref{thm:nc}, and $R=-P_n^F$ is the
negative potential of the convex part. I write $S_n(k)=\sum_{j\le n}e^{2\pi ikx_j}$, so that
$E_n(f)=\sum_{k\ge1}2c_k|S_n(k)|^2$. The proof has three steps.

\smallskip\noindent\emph{Step 1.} The greedy point maximises $-P_n^f=R-P_n^p$ rather than $R$. If the perturbing
potential $P_n^p$ has curvature at most $H$, the chord estimate for $R$ survives with an
error $\frac H2(t-a)(b-t)$ (Section~\ref{sec:nc-chord}).

\smallskip\noindent\emph{Step 2.} The counting argument of Section~\ref{sec:rare} then bounds the mean square of the
second differences of $R$ at mesh $1/N$ by a constant plus $O(H^2/N)$. On the Fourier side
this bounds the energy in each band of frequencies $\Omega\le k<2\Omega$ by a constant plus
$O(H^2/\Omega)$ (Sections~\ref{sec:nc-moment} and~\ref{sec:nc-band}).

\smallskip\noindent\emph{Step 3.} The curvature is controlled by the energy, $H^2\lesssim\max_{j\le n}E_j(f)$. Summing
the bands above a large cutoff makes the coefficient of $H^2$ small. Below the cutoff I use
that the minimum of $P_n^f$ is shallow just before a step that increases the energy, which
bounds the low Fourier coefficients. The curvature error can then be absorbed into the
largest energy so far (Section~\ref{sec:nc-record}).

\smallskip
This looks circular: the energy bounds the curvature, and the curvature bounds the energy.
It closes because at every step where the energy grows the bound has the form
$E_n(f)\le C+O(\log n)+\frac12E^*_n$, where $E^*_n$ is the largest energy so far. The factor
$\frac12<1$ lets $E^*_n$ be absorbed.

\subsection{The chord estimate with a perturbation}\label{sec:nc-chord}
The greedy point $x$ maximises $R-P_n^p$. Its chord gap for $R-P_n^p$
is nonpositive, so by linearity $\Gamma_R(a,x,b)\le\Gamma_{P_n^p}(a,x,b)$.
If $(P_n^p)''\le H$, then $P_n^p-\frac H2t^2$ is concave.
Its chord gap is nonpositive, and the gap of $\frac H2t^2$ is
$\frac H2(x-a)(b-x)$.

These errors add up exactly in the induction of Theorem~\ref{thm:chord}. With $u=t-a$, $v=x-t$
and $w=b-x$ as there, the inductive error on $[a,x]$ is $\frac H2uv$. The error at $x$ is
$\frac H2(u+v)w$, and the splitting formula passes it to $t$ with the weight $\frac u{u+v}$,
giving $\frac H2uw$. The total is $\frac H2u(v+w)=\frac H2(t-a)(b-t)$. Hence, if the curvature
bound $H$ holds for $P_j^p$ at every step $j<n$,
\[
\Gamma_R(a,t,b)\le\frac{\sigma m}2(b-a)+2\sigma\sqrt{(t-a)(b-t)}+\frac H2(t-a)(b-t).
\]
Multiplying by $\frac1{t-a}+\frac1{b-t}$ as in Lemma~\ref{lem:B}, the three terms contribute at
most $\frac94\sigma m$, $2\sigma\cdot\frac3{\sqrt2}<5\sigma$ and $\frac H2(b-a)$ when the two
arms are comparable. So the secant increases of $R$ satisfy
\begin{equation}\label{eq:nc-secant}
\Delta_R(a,t,b)\le \rho_F+\eta\,(b-a),\qquad \rho_F=\tfrac94\sigma m+5\sigma,\quad \eta=\tfrac H2,
\end{equation}
whenever $\frac12\le\frac{t-a}{b-t}\le2$ and $b-a\le1$.

\subsection{Slope changes with a curvature error}\label{sec:nc-moment}
Put $\gamma=\rho_F+1$. Consider a grid of $N\ge2$ equal cells with an arbitrary origin, and let
$d_{N,x}$ be the change of cell slope of $R$ at its $x$-th grid point, as in
Section~\ref{sec:rare}. These changes still sum to zero over a period, but each now carries a
curvature error. I bound their sum of squares in three steps.

\emph{Sums of drops.} Subtracting $\eta t^2$ removes the linear term from
\eqref{eq:nc-secant}, because the secant increase of $\eta t^2$ is exactly $\eta(b-a)$. So
Lemma~\ref{lem:chain} applies to $R-\eta t^2$ on every stretch of cells, with $\rho_F\le\gamma$ in
place of $\rho$. Restoring $\eta t^2$ changes the difference between the last and first cell
slopes of a stretch of $M$ cells by $2\eta(M-1)/N$. Mark $k\ge1$ grid points in one period and
sum over the $k$ cyclic stretches between consecutive marked points, as in the proof of
Lemma~\ref{lem:tail}. The stretch lengths add up to $N$, so the curvature terms add up to at
most $2\eta$, and
\begin{equation}\label{eq:nc-drops}
\sum_{x\ \mathrm{marked}}(-d_{N,x})\le3\gamma k\log_2\frac Nk+2\eta .
\end{equation}

\emph{Counting large drops.} Fix $\lambda>0$ and mark the $k$ grid points with
$d_{N,x}<-\lambda$. If $k\ge1$, the left side of \eqref{eq:nc-drops} exceeds $k\lambda$. Either
$2\eta\ge k\lambda/2$, so that $k\le4\eta/\lambda$, or $k\lambda/2<3\gamma k\log_2(N/k)$, so that
$k<N2^{-\lambda/(6\gamma)}$. Hence
\[
\#\{x:d_{N,x}<-\lambda\}\le\frac{4\eta}\lambda+N2^{-\lambda/(6\gamma)} .
\]
Marking a single point in \eqref{eq:nc-drops} shows that no drop exceeds
$X=3\gamma\log_2N+2\eta$.

\emph{Sum of squares.} Writing $y^2=\int_0^y2\lambda\,d\lambda$ for each negative part
$y=(d_{N,x})_-$ and using the count,
\[
\sum_x(d_{N,x})_-^2=\int_0^X2\lambda\,\#\{x:d_{N,x}<-\lambda\}\,d\lambda
\le8\eta X+2N\int_0^\infty\lambda\,2^{-\lambda/(6\gamma)}\,d\lambda
=8\eta X+\frac{72N\gamma^2}{(\log2)^2}.
\]
Only the shape $C(N\gamma^2+\eta^2)$ of this bound matters below; the explicit constants come
out as follows. Since $\log2\ge\frac23$, the second term is at most $162N\gamma^2$. For the first,
$X=3\gamma\log_2N+2\eta$, and $\log_2N\le3\sqrt N$ because $\log N=2\log\sqrt N\le2(\sqrt N-1)$
and $1/\log2\le\frac32$. So
\[
8\eta X\le72\eta\gamma\sqrt N+16\eta^2\le36N\gamma^2+52\eta^2 ,
\]
where the last step is $2\,(6\gamma\sqrt N)(6\eta)\le36N\gamma^2+36\eta^2$. Hence
\[
\sum_x(d_{N,x})_-^2\le198N\gamma^2+52\eta^2 .
\]
The positive parts are at most $\gamma+2\eta/N$ by \eqref{eq:nc-secant} with arms $1/N$, so their
squares sum to at most $2N\gamma^2+8\eta^2/N\le2N\gamma^2+4\eta^2$. Altogether
\begin{equation}\label{eq:nc-moment}
\sum_x d_{N,x}^2\le200N\gamma^2+56\eta^2 .
\end{equation}

\subsection{Energy in a dyadic band}\label{sec:nc-band}
The change of cell slope at a grid point $t$ is the second difference
$D_NR(t)=N\bigl(R(t+\tfrac1N)+R(t-\tfrac1N)-2R(t)\bigr)$. Averaging \eqref{eq:nc-moment} over the
origin of the grid in $[0,1/N)$, each grid point sweeps out one cell, so
\[
\int_0^1(D_NR)^2\le200\gamma^2+\frac{56\eta^2}N .
\]
On the Fourier side, $D_N$ multiplies the $k$-th coefficient by $-4N\sin^2(\pi k/N)$. Its
absolute value is at least $16k^2/N$ for $|k|\le N/2$, because $\sin y\ge2y/\pi$ on $[0,\pi/2]$.
The $k$-th coefficient of $R$ has absolute value $|\widehat F(k)|\,|S_n(k)|$. Since
$k^2|\widehat p(k)|\to0$, there is $\Omega_0$ with $\widehat F(k)=c_k-\widehat p(k)\ge a/(2k^2)$
for $k\ge\Omega_0$. Take $N=8\Omega$ with $\Omega\ge\Omega_0$. For $\Omega\le k<2\Omega$,
\[
|\widehat{D_NR}(k)|\ge\frac{16k^2}N\cdot\frac a{2k^2}\,|S_n(k)|=\frac a\Omega\,|S_n(k)| .
\]
In this band $c_k\le b/\Omega^2$, so $2c_k|S_n(k)|^2\le\frac{2b}{a^2}|\widehat{D_NR}(k)|^2$.
Put $U=200b\gamma^2/a^2$ and $V=7b/(4a^2)$. Parseval's identity over both signs of $k$, and
$\eta=H/2$, give
\begin{equation}\label{eq:nc-band}
e_\Omega:=\sum_{\Omega\le k<2\Omega}2c_k|S_n(k)|^2
\le\frac b{a^2}\int_0^1(D_NR)^2\le U+\frac{VH^2}\Omega ,
\end{equation}

\subsection{The record argument}\label{sec:nc-record}
\emph{Curvature from energy.} The estimates above need one curvature bound $H$ for all
the potentials $P_j^p$ with $j<n$. Write $E^*_n=\max_{0\le j\le n}E_j(f)$ for the largest energy so far. Since
$E_j(f)\ge2c_k|S_j(k)|^2\ge(2a/k^2)|S_j(k)|^2$, we have $|S_j(k)|\le k\sqrt{E^*_n/(2a)}$ for
$j\le n$. Differentiating the Fourier series of $P_j^p$ twice gives
\[
\bigl\|(P_j^p)''\bigr\|_\infty
\le\sum_{k\ge1}2(2\pi k)^2|\widehat p(k)|\,|S_j(k)|\le\Lambda\sqrt{E^*_n},\qquad
\Lambda=\frac{8\pi^2}{\sqrt{2a}}\sum_{k\ge1}k^3|\widehat p(k)| .
\]
So I take $H=\Lambda\sqrt{E^*_n}$.

\emph{The energy before a growing step.} Let $n\ge\max(m,1)$ and suppose that
$E_{n+1}(f)>E_n(f)$. Since $E_{n+1}(f)-E_n(f)=f(0)+2\min P_n^f$, the minimum is shallow:
$\min P_n^f>-\frac12f(0)$. The function $P_n^f-\min P_n^f$ is nonnegative with integral
$-\min P_n^f$, so every Fourier coefficient of $P_n^f$ has absolute value less than
$\frac12f(0)$, that is, $c_k|S_n(k)|<\frac12f(0)$. Fix an integer $\Omega_1\ge\Omega_0$ and
split the frequencies into three ranges: low frequencies, controlled by the shallow minimum;
frequencies up to $n^2$, controlled by the band estimate; and higher frequencies, which are
small because $|S_n(k)|\le n$.
\begin{itemize}
\item Frequencies $k<\Omega_1$ contribute at most
$\sum_{k<\Omega_1}\frac{f(0)^2}{2c_k}\le\frac{f(0)^2}{2a}\sum_{k<\Omega_1}k^2$.
\item The dyadic bands starting at $\Omega=2^i\Omega_1\le n^2$ cover the frequencies from
$\Omega_1$ to $n^2$. There are at most $1+2\log_2n$ of them, and by \eqref{eq:nc-band} they
contribute at most $U(1+2\log_2n)+VH^2\sum_\Omega\frac1\Omega\le U(1+2\log_2n)+\frac{2V\Lambda^2E^*_n}{\Omega_1}$.
\item Frequencies $k>n^2$ contribute at most $2n^2\sum_{k>n^2}c_k\le2b$, since $|S_n(k)|\le n$.
\end{itemize}
Choose $\Omega_1$ so large that $2V\Lambda^2/\Omega_1\le\frac12$, and let $C_1$ be the sum of
$\frac{f(0)^2}{2a}\sum_{k<\Omega_1}k^2$, $U$ and $2b$. Then
\begin{equation}\label{eq:nc-record}
E_n(f)\le C_1+2U\log_2n+\tfrac12E^*_n
\end{equation}
whenever $n\ge\max(m,1)$ and the next step increases the energy.

\emph{Conclusion.} Since $|f|\le f(0)$, every list of $j$ points has $E_j(f)\le j^2f(0)$.
Enlarge $C_1$ so that $C_1\ge\max(m,1)^2f(0)$. Let $n\ge2$ and let $j+1\le n$ be the first index
with $E_{j+1}(f)=E^*_n$. If $j+1\le\max(m,1)$, then $E^*_n\le C_1$. Otherwise $j\ge\max(m,1)$ and
the step from $j$ to $j+1$ increases the energy, by at most $f(0)$ because $\min P_j^f\le0$.
Applying \eqref{eq:nc-record} at $j$, with $E^*_j\le E^*_n$ and $\log_2j\le\log_2n$,
\[
E^*_n\le E_j(f)+f(0)\le C_1+f(0)+2U\log_2n+\tfrac12E^*_n .
\]
In both cases $E_n(f)\le E^*_n\le2C_1+2f(0)+4U\log_2n$. This is the energy bound of
Theorem~\ref{thm:nc} with $A_0=2C_1+2f(0)$ and $A_1=4U$.

\emph{The potential.} The Cauchy--Schwarz inequality gives
\[
|P_n^f(t)|\le\sum_{k\ge1}2c_k|S_n(k)|\le\Bigl(\sum_{k\ge1}2c_k\Bigr)^{1/2}
\Bigl(\sum_{k\ge1}2c_k|S_n(k)|^2\Bigr)^{1/2}=\sqrt{f(0)E_n(f)} .
\]

\subsection{Without convexity}
For a general kernel with two-sided coefficient bounds I can only prove a power bound. It shows
that convexity is not needed for sublinear energy, and it uses greediness once more, through the
Fejér kernel.

\begin{proposition}\label{prop:full}
Let $f(t)=\sum_{k\ge1}2c_k\cos(2\pi kt)$ with $a/k^2\le c_k\le b/k^2$. Every greedy sequence for $f$
from $m$ points satisfies, for $n\ge1$,
\[
E_n(f)\le 2m^2f(0)+f(0)+\Bigl(2b\,(3+\ln n)+\frac{f(0)^2}a\Bigr)n^{3/4},
\qquad \|P_n^f\|_\infty\le\sqrt{f(0)E_n(f)} .
\]
\end{proposition}

\begin{proof}
Fix $L\ge1$ and let $v_k=\frac{L+1-k}{L+1}$ for $k\le L$ and $v_k=0$ for $k>L$. These are the
Fourier coefficients of the Fejér kernel, which is nonnegative. Hence, if $x$ minimises
$P_n^f$, then $P_n^f(x)$ is at most the Fejér average of $P_n^f$ around $x$, which is
$\sum_kv_k\theta_k$ where $\theta_k$ is the contribution of frequency $k$ to $P_n^f(x)$. Split the energy as
$E_n=\sum_kv_ke_k+W_n$ with $e_k=2c_k|S_n(k)|^2$. Adding $x$ changes $e_k$ by $2c_k+2\theta_k$, so
\[
W_{n+1}-W_n=\sum_k2c_k(1-v_k)+2\Bigl(P_n^f(x)-\sum_kv_k\theta_k\Bigr)\le r_L:=\sum_k2c_k(1-v_k).
\]
Since $1-v_k=\frac k{L+1}$ for $k\le L$, comparing with $b/k^2$ gives
$r_L\le2b(3+\ln L)/(L+1)$.

Now look at a step where the energy grows. As in the record argument, the minimum is shallow,
$c_k|S_n(k)|\le\frac12f(0)$, so $\sum_{k\le L}v_ke_k\le\sum_{k\le L}f(0)^2/c_k\le L^3f(0)^2/a$. Together
with $W_n\le W_m+nr_L$ and $W_m\le E_m\le2m^2f(0)$, this bounds the energy after every growing step,
and hence at all times. The choice $L=\lfloor n^{1/4}\rfloor$ gives the stated bound.
\end{proof}

\subsection{The lower Fourier bound alone}
\begin{proof}[Proof of Proposition~\ref{prop:lower-only}]
Since $s>1$ the series converges absolutely, so $f_s$ is continuous, even and of mean zero,
with $\widehat f_s(\pm k)=\frac12k^{-s}\ge\frac12k^{-2}$. Let $L=2n$, so that $nL-n^2=n^2$
below, and use the Fejér kernel
\[
\Phi_L(t)=\sum_{|k|<L}\Bigl(1-\frac{|k|}L\Bigr)e^{2\pi ikt}
=\frac1L\Bigl|\sum_{r<L}e^{2\pi irt}\Bigr|^2\ge0 .
\]
Sum $\Phi_L(x_i-x_j)$ over all pairs $i,j\le n$. Every term is nonnegative and the $n$ diagonal
terms equal $\Phi_L(0)=L$, so the sum is at least $nL$. On the Fourier side the sum is
$\sum_{|k|<L}(1-\frac{|k|}L)|S_n(k)|^2$, and the term $k=0$ equals $n^2$. Hence
\[
2\sum_{0<k<L}\Bigl(1-\frac kL\Bigr)|S_n(k)|^2\ge nL-n^2=n^2 .
\]
Since $E_n(f_s)=\sum_{k\ge1}k^{-s}|S_n(k)|^2$ and $k^{-s}\ge L^{-s}$ for $k<L$,
\[
E_n(f_s)\ge L^{-s}\sum_{0<k<L}\Bigl(1-\frac kL\Bigr)|S_n(k)|^2\ge\frac{L^{-s}n^2}2=2^{-s-1}n^{2-s}.
\qedhere
\]
\end{proof}

\section{Further results and questions}\label{sec:questions}

The supplement to this article contains further results; none of them is used here. The
following are proved there. For a single starting point and every tie rule, it shows that the limit
superior of $E_n/\log_2n$ is $1/18$, the van der Corput value. For arbitrary starts it gives
$E_n\le2.438\log_2n+O_m(1)$ and arc count error at most $2\log_2n+O_m(1)$, so the starting list
affects only the additive term. Binary-aligned starts attain the coefficient $1/18$. A
product kernel on the two-dimensional torus has sublinear energy. The supplement also gives
conditions on individual scales that would imply the coefficient $1/18$ for every start, and
records numerical observations. Two questions remain open: whether $1/18$ bounds the limit superior for
every starting list, and whether the energy on the torus grows only polylogarithmically.

\subsection{Other kernels}
Theorem~\ref{thm:nc} covers the kernels with $a|k|^{-2}\le\widehat f(k)\le b|k|^{-2}$ that are convex
up to a smooth perturbation. Proposition~\ref{prop:lower-only} shows that the
lower Fourier bound alone allows polynomial energy growth. Is the energy
$O(\log n)$ for every kernel with two-sided bounds?
Proposition~\ref{prop:full} gives $O(n^{3/4}\log n)$. Such a kernel
need not have a measure as its second derivative, so the slope changes cannot be controlled
pointwise as in Section~\ref{sec:chord}. Under the hypotheses of Theorem~\ref{thm:nc}, is the
potential bounded rather than $O(\sqrt{\log n})$? For convex kernels such as the chordal kernel of
Corollary~\ref{cor:chordal} it is bounded by Theorem~\ref{thm:pot}. The supplement gives a triangular kernel with bounded potentials and linear arc count error.

\subsection{The logarithmic kernel}
For $-\log|2\sin\pi x|$ the slope at $0$ is infinite and the chord estimate fails.
Steinerberger \cite[Conjecture~1]{Ste19} asks for normalized star
discrepancy $O((\log n)/n)$ for the greedy rule without an exclusion
window. This is the greedy Leja rule on the unit circle.
For distinct initial points, Steinerberger \cite[Theorem~2]{Ste21}
proved the time-averaged bound
$N^{-1}\sum_{n=1}^N\|K_n\|_{L^1}=O((\log N)^2)$,
where $K_n$ is the sawtooth sum $K$ of Section~\ref{sec:Q} built from $x_1,\dots,x_n$.

\section*{Formalisation, data and code}

Every numbered result of this article is checked in Lean~4 with Mathlib. The supplement lists
the Lean declarations, the cited results used in the text, and the few standard
identifications made in prose, such as the Fourier expansion of $B_2$. Each listed declaration depends
only on the standard axioms \texttt{propext}, \texttt{Classical.choice} and \texttt{Quot.sound}.
The archive \nolinkurl{reproducibility.tar.gz} contains the Lean sources with the pinned
toolchain, the experiment code, its inputs and its recorded results. The archive, the article
and the supplement are deposited on Zenodo, and the same materials are in the GitHub repository:
\begin{center}
\href{https://doi.org/10.5281/zenodo.24678609}{doi:10.5281/zenodo.24678609},\\
\url{https://github.com/KoksalBerkay/bounded-integrated-discrepancy}.
\end{center}

\section*{Use of AI tools}
Claude Opus~5.5 (Anthropic), run in Claude Code, and GPT-6.2 Sol (OpenAI), run in Codex, were
used to explore proof strategies, write the Lean formalisation and the experiment code, search
the literature, and draft and revise the text.

\end{document}

%% file: preamble.tex
\usepackage[T1]{fontenc}
\usepackage{lmodern}
\usepackage[utf8]{inputenc}
\usepackage{amssymb,amsthm,mathtools,booktabs}
\usepackage[margin=1.1in]{geometry}
\usepackage{tikz,pgfplots,float}
\pgfplotsset{compat=1.18}
\usepackage{hyperref}

\newtheorem{theorem}{Theorem}
\newtheorem{lemma}[theorem]{Lemma}
\newtheorem{proposition}[theorem]{Proposition}
\newtheorem{corollary}[theorem]{Corollary}
\theoremstyle{remark}

\newtheorem{example}[theorem]{Example}
\newcommand{\T}{\mathbb T}
\newcommand{\Sl}{\operatorname{sl}}

\makeatletter
\def\ps@headings{\ps@empty
  \def\@evenhead{\setTrue{runhead}\normalfont\scriptsize
    \rlap{\thepage}\hfil\def\thanks{\protect\thanks@warning}\leftmark{}{}\hfil}
  \def\@oddhead{\setTrue{runhead}\normalfont\scriptsize\hfil
    \def\thanks{\protect\thanks@warning}\leftmark{}{}\quad\textendash\quad\rightmark{}{}\hfil
    \llap{\thepage}}
  \let\@mkboth\markboth}
\makeatother

%% file: fig_intro.tex
\begin{tikzpicture}[font=\small]
\pgfplotsset{compat=1.18,every axis/.append style={
  scale only axis,anchor=south west,axis lines=left,axis line style={black!60},
  tick align=outside,major tick length=2pt,
  tick label style={font=\small},label style={font=\small},
  enlargelimits=false,clip=false}}
\begin{axis}[width=0.405\textwidth,height=3.65cm,
  xmin=0,xmax=1,ymin=-0.145,ymax=0.155,
  xtick={0,0.06666667,0.33333333,0.8,1},
  xticklabels={$0$,$\frac1{15}$,$\frac13$,$\frac45$,$1$},
  ytick={-0.1,0,0.1}, title={$P_2(t)$}, xlabel={$t$}]
\addplot[black!28,thin] coordinates {
  (0,0) (1,0)
};
\addplot[dashed,black!55] coordinates {
  (0.06666667,0) (0.06666667,-0.05777778)
};
\addplot[black,thick] coordinates {
  (0,-0.04888889) (0.00208333,-0.04943576) (0.00416667,-0.04996528) (0.00625,-0.05047743) (0.00833333,-0.05097222)
  (0.01041667,-0.05144965) (0.0125,-0.05190972) (0.01458333,-0.05235243) (0.01666667,-0.05277778) (0.01875,-0.05318576)
  (0.02083333,-0.05357639) (0.02291667,-0.05394965) (0.025,-0.05430556) (0.02708333,-0.0546441) (0.02916667,-0.05496528)
  (0.03125,-0.0552691) (0.03333333,-0.05555556) (0.03541667,-0.05582465) (0.0375,-0.05607639) (0.03958333,-0.05631076)
  (0.04166667,-0.05652778) (0.04375,-0.05672743) (0.04583333,-0.05690972) (0.04791667,-0.05707465) (0.05,-0.05722222)
  (0.05208333,-0.05735243) (0.05416667,-0.05746528) (0.05625,-0.05756076) (0.05833333,-0.05763889) (0.06041667,-0.05769965)
  (0.0625,-0.05774306) (0.06458333,-0.0577691) (0.06666667,-0.05777778) (0.075,-0.05763889) (0.08333333,-0.05722222)
  (0.09166667,-0.05652778) (0.1,-0.05555556) (0.10833333,-0.05430556) (0.11666667,-0.05277778) (0.125,-0.05097222)
  (0.13333333,-0.04888889) (0.14166667,-0.04652778) (0.15,-0.04388889) (0.15833333,-0.04097222) (0.16666667,-0.03777778)
  (0.175,-0.03430556) (0.18333333,-0.03055556) (0.19166667,-0.02652778) (0.2,-0.02222222) (0.20833333,-0.01763889)
  (0.21666667,-0.01277778) (0.225,-0.00763889) (0.23333333,-0.00222222) (0.24166667,0.00347222) (0.25,0.00944444)
  (0.25833333,0.01569444) (0.26666667,0.02222222) (0.275,0.02902778) (0.28333333,0.03611111) (0.29166667,0.04347222)
  (0.3,0.05111111) (0.30833333,0.05902778) (0.31666667,0.06722222) (0.325,0.07569444) (0.33333333,0.08444444)
  (0.34791667,0.07125868) (0.3625,0.05892361) (0.37708333,0.04743924) (0.39166667,0.03680556) (0.40625,0.02702257)
  (0.42083333,0.01809028) (0.43541667,0.01000868) (0.45,0.00277778) (0.46458333,-0.00360243) (0.47916667,-0.00913194)
  (0.49375,-0.01381076) (0.50833333,-0.01763889) (0.52291667,-0.02061632) (0.5375,-0.02274306) (0.55208333,-0.0240191)
  (0.56666667,-0.02444444) (0.58125,-0.0240191) (0.59583333,-0.02274306) (0.61041667,-0.02061632) (0.625,-0.01763889)
  (0.63958333,-0.01381076) (0.65416667,-0.00913194) (0.66875,-0.00360243) (0.68333333,0.00277778) (0.69791667,0.01000868)
  (0.7125,0.01809028) (0.72708333,0.02702257) (0.74166667,0.03680556) (0.75625,0.04743924) (0.77083333,0.05892361)
  (0.78541667,0.07125868) (0.8,0.08444444) (0.80625,0.0778559) (0.8125,0.07142361) (0.81875,0.06514757)
  (0.825,0.05902778) (0.83125,0.05306424) (0.8375,0.04725694) (0.84375,0.0416059) (0.85,0.03611111)
  (0.85625,0.03077257) (0.8625,0.02559028) (0.86875,0.02056424) (0.875,0.01569444) (0.88125,0.0109809)
  (0.8875,0.00642361) (0.89375,0.00202257) (0.9,-0.00222222) (0.90625,-0.00631076) (0.9125,-0.01024306)
  (0.91875,-0.0140191) (0.925,-0.01763889) (0.93125,-0.02110243) (0.9375,-0.02440972) (0.94375,-0.02756076)
  (0.95,-0.03055556) (0.95625,-0.0333941) (0.9625,-0.03607639) (0.96875,-0.03860243) (0.975,-0.04097222)
  (0.98125,-0.04318576) (0.9875,-0.04524306) (0.99375,-0.0471441) (1,-0.04888889)
};
\addplot[black,only marks,mark=*,mark size=1.7pt] coordinates {
  (0.33333333,0) (0.8,0)
};
\addplot[black,only marks,mark=o,mark options={solid,fill=white},mark size=1.8pt] coordinates {
  (0.06666667,-0.05777778)
};
\end{axis}
\begin{axis}[at={(0.48\textwidth,0)},width=0.405\textwidth,height=3.65cm,
  xmin=0,xmax=1,ymin=-0.145,ymax=0.155,
  xtick={0,0.06666667,0.33333333,0.8,1},
  xticklabels={$0$,$\frac1{15}$,$\frac13$,$\frac45$,$1$},
  ytick={-0.1,0,0.1}, title={$P_3(t)$}, xlabel={$t$}]
\addplot[black!28,thin] coordinates {
  (0,0) (1,0)
};
\addplot[black!35] coordinates {
  (0.06666667,0) (0.06666667,0.10888889)
};
\addplot[black,thick] coordinates {
  (0,0.05555556) (0.00208333,0.05681858) (0.00416667,0.05810764) (0.00625,0.05942274) (0.00833333,0.06076389)
  (0.01041667,0.06213108) (0.0125,0.06352431) (0.01458333,0.06494358) (0.01666667,0.06638889) (0.01875,0.06786024)
  (0.02083333,0.06935764) (0.02291667,0.07088108) (0.025,0.07243056) (0.02708333,0.07400608) (0.02916667,0.07560764)
  (0.03125,0.07723524) (0.03333333,0.07888889) (0.03541667,0.08056858) (0.0375,0.08227431) (0.03958333,0.08400608)
  (0.04166667,0.08576389) (0.04375,0.08754774) (0.04583333,0.08935764) (0.04791667,0.09119358) (0.05,0.09305556)
  (0.05208333,0.09494358) (0.05416667,0.09685764) (0.05625,0.09879774) (0.05833333,0.10076389) (0.06041667,0.10275608)
  (0.0625,0.10477431) (0.06458333,0.10681858) (0.06666667,0.10888889) (0.075,0.10076389) (0.08333333,0.09305556)
  (0.09166667,0.08576389) (0.1,0.07888889) (0.10833333,0.07243056) (0.11666667,0.06638889) (0.125,0.06076389)
  (0.13333333,0.05555556) (0.14166667,0.05076389) (0.15,0.04638889) (0.15833333,0.04243056) (0.16666667,0.03888889)
  (0.175,0.03576389) (0.18333333,0.03305556) (0.19166667,0.03076389) (0.2,0.02888889) (0.20833333,0.02743056)
  (0.21666667,0.02638889) (0.225,0.02576389) (0.23333333,0.02555556) (0.24166667,0.02576389) (0.25,0.02638889)
  (0.25833333,0.02743056) (0.26666667,0.02888889) (0.275,0.03076389) (0.28333333,0.03305556) (0.29166667,0.03576389)
  (0.3,0.03888889) (0.30833333,0.04243056) (0.31666667,0.04638889) (0.325,0.05076389) (0.33333333,0.05555556)
  (0.34791667,0.03577691) (0.3625,0.01727431) (0.37708333,0.00004774) (0.39166667,-0.01590278) (0.40625,-0.03057726)
  (0.42083333,-0.04397569) (0.43541667,-0.05609809) (0.45,-0.06694444) (0.46458333,-0.07651476) (0.47916667,-0.08480903)
  (0.49375,-0.09182726) (0.50833333,-0.09756944) (0.52291667,-0.10203559) (0.5375,-0.10522569) (0.55208333,-0.10713976)
  (0.56666667,-0.10777778) (0.58125,-0.10713976) (0.59583333,-0.10522569) (0.61041667,-0.10203559) (0.625,-0.09756944)
  (0.63958333,-0.09182726) (0.65416667,-0.08480903) (0.66875,-0.07651476) (0.68333333,-0.06694444) (0.69791667,-0.05609809)
  (0.7125,-0.04397569) (0.72708333,-0.03057726) (0.74166667,-0.01590278) (0.75625,0.00004774) (0.77083333,0.01727431)
  (0.78541667,0.03577691) (0.8,0.05555556) (0.80625,0.05192274) (0.8125,0.04852431) (0.81875,0.04536024)
  (0.825,0.04243056) (0.83125,0.03973524) (0.8375,0.03727431) (0.84375,0.03504774) (0.85,0.03305556)
  (0.85625,0.03129774) (0.8625,0.02977431) (0.86875,0.02848524) (0.875,0.02743056) (0.88125,0.02661024)
  (0.8875,0.02602431) (0.89375,0.02567274) (0.9,0.02555556) (0.90625,0.02567274) (0.9125,0.02602431)
  (0.91875,0.02661024) (0.925,0.02743056) (0.93125,0.02848524) (0.9375,0.02977431) (0.94375,0.03129774)
  (0.95,0.03305556) (0.95625,0.03504774) (0.9625,0.03727431) (0.96875,0.03973524) (0.975,0.04243056)
  (0.98125,0.04536024) (0.9875,0.04852431) (0.99375,0.05192274) (1,0.05555556)
};
\addplot[black,only marks,mark=*,mark size=1.7pt] coordinates {
  (0.33333333,0) (0.8,0) (0.06666667,0)
};
\addplot[black,only marks,mark=*,mark size=1.8pt] coordinates {
  (0.06666667,0.10888889)
};
\end{axis}
\end{tikzpicture}

%% file: fig_QK.tex
\begin{tikzpicture}[font=\small]
\pgfplotsset{compat=1.18,every axis/.append style={
  scale only axis,anchor=south west,axis lines=left,axis line style={black!60},
  tick align=outside,major tick length=2pt,
  tick label style={font=\small},label style={font=\small},
  enlargelimits=false,clip=false}}
\begin{axis}[at={(0,4.05cm)},width=0.73\textwidth,height=3.05cm,
  xmin=0,xmax=1,ymin=-0.10,ymax=0.075,xtick=\empty,ytick={-0.05,0,0.05},
  yticklabel={\pgfmathprintnumber[fixed]{\tick}}]
\fill[black!10] (axis cs:0.2,-0.1) rectangle (axis cs:0.7,0.075);
\addplot[black!28,thin] coordinates {
  (0,0) (1,0)
};
\addplot[black,thick] coordinates {
  (0,0.00579861) (0.00208333,0.00465929) (0.00416667,0.00349826) (0.00625,0.00231554) (0.00833333,0.00111111)
  (0.01041667,-0.00011502) (0.0125,-0.00136285) (0.01458333,-0.00263238) (0.01666667,-0.00392361) (0.01875,-0.00523655)
  (0.02083333,-0.00657118) (0.02291667,-0.00792752) (0.025,-0.00930556) (0.02708333,-0.0107053) (0.02916667,-0.01212674)
  (0.03125,-0.01356988) (0.03333333,-0.01503472) (0.03541667,-0.01652127) (0.0375,-0.01802951) (0.03958333,-0.01955946)
  (0.04166667,-0.02111111) (0.04375,-0.02268446) (0.04583333,-0.02427951) (0.04791667,-0.02589627) (0.05,-0.02753472)
  (0.05208333,-0.02919488) (0.05416667,-0.03087674) (0.05625,-0.0325803) (0.05833333,-0.03430556) (0.06041667,-0.03605252)
  (0.0625,-0.03782118) (0.06458333,-0.03961155) (0.06666667,-0.04142361) (0.07057292,-0.04097348) (0.07447917,-0.04059964)
  (0.07838542,-0.04030209) (0.08229167,-0.04008084) (0.08619792,-0.03993588) (0.09010417,-0.03986721) (0.09401042,-0.03987484)
  (0.09791667,-0.03995877) (0.10182292,-0.04011898) (0.10572917,-0.0403555) (0.10963542,-0.0406683) (0.11354167,-0.0410574)
  (0.11744792,-0.04152279) (0.12135417,-0.04206448) (0.12526042,-0.04268246) (0.12916667,-0.04337674) (0.13307292,-0.0441473)
  (0.13697917,-0.04499417) (0.14088542,-0.04591732) (0.14479167,-0.04691678) (0.14869792,-0.04799252) (0.15260417,-0.04914456)
  (0.15651042,-0.05037289) (0.16041667,-0.05167752) (0.16432292,-0.05305844) (0.16822917,-0.05451565) (0.17213542,-0.05604916)
  (0.17604167,-0.05765896) (0.17994792,-0.05934506) (0.18385417,-0.06110745) (0.18776042,-0.06294613) (0.19166667,-0.06486111)
  (0.19609375,-0.06269657) (0.20052083,-0.06063002) (0.20494792,-0.05866147) (0.209375,-0.05679091) (0.21380208,-0.05501834)
  (0.21822917,-0.05334378) (0.22265625,-0.05176721) (0.22708333,-0.05028863) (0.23151042,-0.04890805) (0.2359375,-0.04762546)
  (0.24036458,-0.04644087) (0.24479167,-0.04535428) (0.24921875,-0.04436568) (0.25364583,-0.04347507) (0.25807292,-0.04268246)
  (0.2625,-0.04198785) (0.26692708,-0.04139123) (0.27135417,-0.04089261) (0.27578125,-0.04049198) (0.28020833,-0.04018934)
  (0.28463542,-0.03998471) (0.2890625,-0.03987807) (0.29348958,-0.03986942) (0.29791667,-0.03995877) (0.30234375,-0.04014611)
  (0.30677083,-0.04043145) (0.31119792,-0.04081479) (0.315625,-0.04129612) (0.32005208,-0.04187544) (0.32447917,-0.04255276)
  (0.32890625,-0.04332808) (0.33333333,-0.04420139) (0.340625,-0.03856174) (0.34791667,-0.03318793) (0.35520833,-0.02807997)
  (0.3625,-0.02323785) (0.36979167,-0.01866157) (0.37708333,-0.01435113) (0.384375,-0.01030653) (0.39166667,-0.00652778)
  (0.39895833,-0.00301487) (0.40625,0.0002322) (0.41354167,0.00321343) (0.42083333,0.00592882) (0.428125,0.00837836)
  (0.43541667,0.01056207) (0.44270833,0.01247993) (0.45,0.01413194) (0.45729167,0.01551812) (0.46458333,0.01663845)
  (0.471875,0.01749295) (0.47916667,0.0180816) (0.48645833,0.01840441) (0.49375,0.01846137) (0.50104167,0.0182525)
  (0.50833333,0.01777778) (0.515625,0.01703722) (0.52291667,0.01603082) (0.53020833,0.01475857) (0.5375,0.01322049)
  (0.54479167,0.01141656) (0.55208333,0.00934679) (0.559375,0.00701118) (0.56666667,0.00440972) (0.57395833,0.00883409)
  (0.58125,0.01299262) (0.58854167,0.01688531) (0.59583333,0.02051215) (0.603125,0.02387316) (0.61041667,0.02696832)
  (0.61770833,0.02979763) (0.625,0.03236111) (0.63229167,0.03465875) (0.63958333,0.03669054) (0.646875,0.03845649)
  (0.65416667,0.0399566) (0.66145833,0.04119086) (0.66875,0.04215929) (0.67604167,0.04286187) (0.68333333,0.04329861)
  (0.690625,0.04346951) (0.69791667,0.04337457) (0.70520833,0.04301378) (0.7125,0.04238715) (0.71979167,0.04149468)
  (0.72708333,0.04033637) (0.734375,0.03891222) (0.74166667,0.03722222) (0.74895833,0.03526638) (0.75625,0.0330447)
  (0.76354167,0.03055718) (0.77083333,0.02780382) (0.778125,0.02478461) (0.78541667,0.02149957) (0.79270833,0.01794868)
  (0.8,0.01413194) (0.80625,0.01689887) (0.8125,0.01947049) (0.81875,0.02184679) (0.825,0.02402778)
  (0.83125,0.02601345) (0.8375,0.02780382) (0.84375,0.02939887) (0.85,0.03079861) (0.85625,0.03200304)
  (0.8625,0.03301215) (0.86875,0.03382595) (0.875,0.03444444) (0.88125,0.03486762) (0.8875,0.03509549)
  (0.89375,0.03512804) (0.9,0.03496528) (0.90625,0.0346072) (0.9125,0.03405382) (0.91875,0.03330512)
  (0.925,0.03236111) (0.93125,0.03122179) (0.9375,0.02988715) (0.94375,0.0283572) (0.95,0.02663194)
  (0.95625,0.02471137) (0.9625,0.02259549) (0.96875,0.02028429) (0.975,0.01777778) (0.98125,0.01507595)
  (0.9875,0.01217882) (0.99375,0.00908637) (1,0.00579861)
};
\node[anchor=south east] at (rel axis cs:0,1) {$Q$};
\node[anchor=south] at (axis cs:0.45,0.075) {$(\alpha,\beta]$};
\end{axis}
\begin{axis}[width=0.73\textwidth,height=3.05cm,
  xmin=0,xmax=1,ymin=-0.9,ymax=0.9,xtick={0,0.2,0.7,1},
  xticklabels={$0$,$\alpha$,$\beta$,$1$},ytick={-0.5,0,0.5}]
\fill[black!10] (axis cs:0.2,-0.9) rectangle (axis cs:0.7,0.9);
\addplot[black!28,thin] coordinates {
  (0,0) (1,0)
};
\addplot[black,thick] coordinates {
  (0,-0.54166667) (0.06666667,-0.875)
};
\addplot[black,thick] coordinates {
  (0.06666667,0.125) (0.19166667,-0.5)
};
\addplot[black,thick] coordinates {
  (0.19166667,0.5) (0.33333333,-0.20833333)
};
\addplot[black,thick] coordinates {
  (0.33333333,0.79166667) (0.56666667,-0.375)
};
\addplot[black,thick] coordinates {
  (0.56666667,0.625) (0.8,-0.54166667)
};
\addplot[black,thick] coordinates {
  (0.8,0.45833333) (1,-0.54166667)
};
\addplot[black,only marks,mark=o,mark size=1.65pt,mark options={fill=white}] coordinates {
  (0.06666667,-0.875) (0.19166667,-0.5) (0.33333333,-0.20833333) (0.56666667,-0.375) (0.8,-0.54166667)
};
\addplot[black,only marks,mark=*,mark size=1.65pt] coordinates {
  (0.06666667,0.125) (0.19166667,0.5) (0.33333333,0.79166667) (0.56666667,0.625) (0.8,0.45833333)
};
\node[anchor=south east] at (rel axis cs:0,1) {$K$};
\node[anchor=west,xshift=4pt] at (rel axis cs:1,0) {$t$};
\end{axis}
\end{tikzpicture}

%% file: fig_chord.tex
\begin{tikzpicture}[font=\small]
\pgfplotsset{compat=1.18,every axis/.append style={
  scale only axis,anchor=south west,axis lines=left,axis line style={black!60},
  tick align=outside,major tick length=2pt,
  tick label style={font=\small},label style={font=\small},
  enlargelimits=false,clip=false}}
\begin{axis}[width=0.72\textwidth,height=4.8cm,
  xmin=0.125,xmax=0.875,ymin=-0.105,ymax=0.114,axis y line=none,
  xtick={0.16,0.34,0.5,0.84},
  xticklabels={$a$,$t$,$x$,$b$},ytick=\empty]
\draw[black!35,densely dotted] (axis cs:0.34,-0.105) -- (axis cs:0.34,0.05772708);
\draw[black!38,thin] (axis cs:0.16,-0.03226667) -- (axis cs:0.84,-0.03226667);
\draw[black!55,thin] (axis cs:0.16,0.02546667) -- (axis cs:0.84,0.02546667);
\draw[black!55,thin] (axis cs:0.16,0.02546667) -- (axis cs:0.5,-0.08333333);
\addplot[black,thick] coordinates {
  (0.16,-0.03226667) (0.170625,-0.02515456) (0.18125,-0.01826823) (0.191875,-0.01160768) (0.2025,-0.00517292)
  (0.213125,0.00103607) (0.22375,0.00701927) (0.234375,0.01277669) (0.245,0.01830833) (0.255625,0.02361419)
  (0.26625,0.02869427) (0.276875,0.03354857) (0.2875,0.03817708) (0.298125,0.04257982) (0.30875,0.04675677)
  (0.319375,0.05070794) (0.33,0.05443333) (0.340625,0.05793294) (0.35125,0.06120677) (0.361875,0.06425482)
  (0.3725,0.06707708) (0.383125,0.06967357) (0.39375,0.07204427) (0.404375,0.07418919) (0.415,0.07610833)
  (0.425625,0.07780169) (0.43625,0.07926927) (0.446875,0.08051107) (0.4575,0.08152708) (0.468125,0.08231732)
  (0.47875,0.08288177) (0.489375,0.08322044) (0.5,0.08333333) (0.510625,0.08322044) (0.52125,0.08288177)
  (0.531875,0.08231732) (0.5425,0.08152708) (0.553125,0.08051107) (0.56375,0.07926927) (0.574375,0.07780169)
  (0.585,0.07610833) (0.595625,0.07418919) (0.60625,0.07204427) (0.616875,0.06967357) (0.6275,0.06707708)
  (0.638125,0.06425482) (0.64875,0.06120677) (0.659375,0.05793294) (0.67,0.05443333) (0.680625,0.05070794)
  (0.69125,0.04675677) (0.701875,0.04257982) (0.7125,0.03817708) (0.723125,0.03354857) (0.73375,0.02869427)
  (0.744375,0.02361419) (0.755,0.01830833) (0.765625,0.01277669) (0.77625,0.00701927) (0.786875,0.00103607)
  (0.7975,-0.00517292) (0.808125,-0.01160768) (0.81875,-0.01826823) (0.829375,-0.02515456) (0.84,-0.03226667)
};
\addplot[black,thick,densely dashed] coordinates {
  (0.16,0.02546667) (0.170625,0.02906589) (0.18125,0.03221354) (0.191875,0.03490964) (0.2025,0.03715417)
  (0.213125,0.03894714) (0.22375,0.04028854) (0.234375,0.04117839) (0.245,0.04161667) (0.255625,0.04160339)
  (0.26625,0.04113854) (0.276875,0.04022214) (0.2875,0.03885417) (0.298125,0.03703464) (0.30875,0.03476354)
  (0.319375,0.03204089) (0.33,0.02886667) (0.340625,0.02524089) (0.35125,0.02116354) (0.361875,0.01663464)
  (0.3725,0.01165417) (0.383125,0.00622214) (0.39375,0.00033854) (0.404375,-0.00599661) (0.415,-0.01278333)
  (0.425625,-0.02002161) (0.43625,-0.02771146) (0.446875,-0.03585286) (0.4575,-0.04444583) (0.468125,-0.05349036)
  (0.47875,-0.06298646) (0.489375,-0.07293411) (0.5,-0.08333333) (0.510625,-0.07293411) (0.52125,-0.06298646)
  (0.531875,-0.05349036) (0.5425,-0.04444583) (0.553125,-0.03585286) (0.56375,-0.02771146) (0.574375,-0.02002161)
  (0.585,-0.01278333) (0.595625,-0.00599661) (0.60625,0.00033854) (0.616875,0.00622214) (0.6275,0.01165417)
  (0.638125,0.01663464) (0.64875,0.02116354) (0.659375,0.02524089) (0.67,0.02886667) (0.680625,0.03204089)
  (0.69125,0.03476354) (0.701875,0.03703464) (0.7125,0.03885417) (0.723125,0.04022214) (0.73375,0.04113854)
  (0.744375,0.04160339) (0.755,0.04161667) (0.765625,0.04117839) (0.77625,0.04028854) (0.786875,0.03894714)
  (0.7975,0.03715417) (0.808125,0.03490964) (0.81875,0.03221354) (0.829375,0.02906589) (0.84,0.02546667)
};
\addplot[black,only marks,mark=*,mark size=1.6pt] coordinates {
  (0.5,0.08333333) (0.5,-0.08333333)
};
\draw[<->,black!65,thin,shorten <=2pt,shorten >=1pt] (axis cs:0.5,-0.08333333) --
  (axis cs:0.5,0.02546667);
\node[anchor=west,text=black!75] at (axis cs:0.518,-0.079)
  {$\Gamma_{R_{\rm new}}(a,x,b)$};
\node[anchor=south] at (axis cs:0.5,0.08333333) {$R$};
\node[anchor=south] at (axis cs:0.76,0.04141042) {$R_{\rm new}$};
\node[anchor=north,text=black!70] at (axis cs:0.68,-0.03226667) {chord of $R$};
\node[anchor=south,text=black!70] at (axis cs:0.562,0.02546667)
  {chord of $R_{\rm new}$};
\end{axis}
\end{tikzpicture}

%% file: fig_chain.tex
\begin{tikzpicture}[font=\small]
\begin{scope}[x=.085\textwidth,y=1cm]
\fill[black!10] (0,-.09) rectangle (1,.09);
\fill[black!10] (7,-.09) rectangle (8,.09);
\draw[thick] (0,0) -- (8,0);
\foreach \i in {0,...,8} { \draw[thick] (\i,-0.11) -- (\i,0.11); }
\fill[black!10] (1,1.41) rectangle (7,1.59);
\draw[thick] (1,1.5) -- (7,1.5);
\foreach \i in {1,3,5,7} {
  \draw[thick] (\i,1.39) -- (\i,1.61);
  \draw[black!35,densely dotted] (\i,.14) -- (\i,1.36);
}
\fill (0.5,0.45) circle[radius=1.5pt];
\fill (2,1.95) circle[radius=1.5pt];
\fill (4,1.95) circle[radius=1.5pt];
\fill (6,1.95) circle[radius=1.5pt];
\fill (7.5,0.45) circle[radius=1.5pt];
\draw[->,semithick,shorten <=2pt,shorten >=2pt] (0.5,0.45) -- node[pos=.45,left=3pt] {$\le\rho$} (2,1.95);
\draw[->,semithick,shorten <=2pt,shorten >=2pt] (2,1.95) -- node[above=1pt] {$\le\rho$} (4,1.95);
\draw[->,semithick,shorten <=2pt,shorten >=2pt] (4,1.95) -- node[above=1pt] {$\le\rho$} (6,1.95);
\draw[->,semithick,shorten <=2pt,shorten >=2pt] (6,1.95) -- node[pos=.55,right=3pt] {$\le\rho$} (7.5,0.45);
\node[anchor=east] at (-.2,0) {length $s$};
\node[anchor=east] at (.8,1.5) {length $2s$};
\node[below=5pt] at (0,0) {$\alpha$};
\node[below=5pt] at (8,0) {$\alpha+8s$};
\end{scope}
\end{tikzpicture}

%% file: fig_corner.tex
\begin{tikzpicture}[font=\small]
\begin{axis}[width=0.6\textwidth,height=4.2cm,
  scale only axis,axis lines=middle,axis line style={black!60},
  tick align=outside,major tick length=2pt,
  xmin=0,xmax=1.05,ymin=-0.13,ymax=0.14,
  xtick={0,0.3,0.7,1},xticklabels={$0$,$0.3$,$0.7$,$1$},
  ytick=\empty,xlabel={$u$},xlabel style={anchor=west},
  clip=false]
\addplot[black,thick] coordinates {(0,0.105) (0.3,-0.105) (1,0.105)};
\addplot[black,thick,densely dashed] coordinates {(0,0.105) (0.7,-0.105) (1,0.105)};
\node[anchor=north] at (axis cs:0.3,-0.11) {$\kappa_{0.3}$};
\node[anchor=north] at (axis cs:0.7,-0.11) {$\kappa_{0.7}$};
\end{axis}
\end{tikzpicture}

%% file: main.bbl
\clearpage
\begin{thebibliography}{99}
\bibitem{BKMS} D.~Bilyk, L.~Kryvonos, R.~W.~Matzke, E.~Saff, \emph{Energy,
polarization, and separation of greedy sequences for Riesz and Green kernels},
2026, \href{https://arxiv.org/abs/2604.14326}{arXiv:2604.14326}.
\bibitem{BS} L.~Brown, S.~Steinerberger, \emph{Positive-definite functions,
exponential sums and the greedy algorithm: a curious phenomenon}, J. Complexity 61
(2020), 101485. \href{https://doi.org/10.1016/j.jco.2020.101485}{doi:10.1016/j.jco.2020.101485}.
\bibitem{CF} H.~Chaix, H.~Faure, \emph{Discr\'epance et diaphonie en dimension un}, Acta Arith.
63 (1993), 103--141. \href{https://doi.org/10.4064/aa-63-2-103-141}{doi:10.4064/aa-63-2-103-141}.
\bibitem{Den1} K.~B.~Denkta\c{s}, \emph{Bounded integrated discrepancy of greedy
$L^2$ sequences, with a Lean formalization} (2026), Zenodo,
\href{https://doi.org/10.5281/zenodo.24542921}{doi:10.5281/zenodo.24542921}.
\bibitem{Den2} K.~B.~Denkta\c{s}, \emph{Greedy $L^2$ sequences have logarithmic
star discrepancy, with a Lean formalization} (2026), Zenodo,
\href{https://doi.org/10.5281/zenodo.24556273}{doi:10.5281/zenodo.24556273}.
\bibitem{Gra} C.~Graham, \emph{Irregularity of distribution in Wasserstein
distance}, J. Fourier Anal. Appl. 26 (2020), 75.
\href{https://doi.org/10.1007/s00041-020-09786-y}{doi:10.1007/s00041-020-09786-y}.
\bibitem{Kirk} N.~Kirk, \emph{On Proinov's lower bound for the diaphony},
Unif. Distrib. Theory 15 (2020), no.~2, 39--72.
\href{https://doi.org/10.2478/udt-2020-0010}{doi:10.2478/udt-2020-0010}.
\bibitem{Kri} R.~Kritzinger, \emph{Uniformly distributed sequences generated by
a greedy minimization of the $L_2$ discrepancy}, Moscow J. Combin. Number
Theory 11 (2022), 215--236.
\href{https://doi.org/10.2140/moscow.2022.11.215}{doi:10.2140/moscow.2022.11.215}.
\bibitem{LGM1} A.~L\'opez-Garc\'ia, R.~E.~McCleary, \emph{Asymptotics of greedy
energy sequences on the unit circle and the sphere}, J. Math. Anal. Appl. 504
(2021), 125269. \href{https://doi.org/10.1016/j.jmaa.2021.125269}{doi:10.1016/j.jmaa.2021.125269}.
\bibitem{LMD} A.~L\'opez-Garc\'ia, E.~Mi\~na-D\'iaz, \emph{Higher-order asymptotics
for the energy of greedy sequences on the unit circle}, 2026,
\href{https://arxiv.org/abs/2604.12226}{arXiv:2604.12226}.
\bibitem{Pau} F.~Pausinger, \emph{Greedy energy minimization can count in binary:
point charges and the van der Corput sequence}, Ann. Mat. Pura Appl. 200 (2021),
165--186. \href{https://doi.org/10.1007/s10231-020-00990-7}{doi:10.1007/s10231-020-00990-7}.
\bibitem{Pro} P.~D.~Proinov, \emph{On irregularities of distribution}, C. R. Acad.
Bulgare Sci. 39 (1986), no.~9, 31--34.
\bibitem{Sch} W.~M.~Schmidt, \emph{Irregularities of distribution VII}, Acta
Arith. 21 (1972), 45--50. \href{https://doi.org/10.4064/aa-21-1-45-50}{doi:10.4064/aa-21-1-45-50}.
\bibitem{Ste19} S.~Steinerberger, \emph{Dynamically defined sequences with small
discrepancy}, Monatsh. Math. 191 (2020), 639--655.
\href{https://doi.org/10.1007/s00605-019-01360-z}{doi:10.1007/s00605-019-01360-z}.
\bibitem{Ste21} S.~Steinerberger, \emph{Polynomials with zeros on the unit circle:
regularity of Leja sequences}, Mathematika 67 (2021), 553--568.
\href{https://doi.org/10.1112/mtk.12089}{doi:10.1112/mtk.12089}.
\bibitem{SteOpen} S.~Steinerberger,
\href{https://faculty.washington.edu/steinerb/openproblems.pdf}{\emph{Some open problems}},
revision of March 31, 2026.
\end{thebibliography}
